\documentclass[11pt]{article}
 
\usepackage{amsmath, graphicx, amsfonts,amssymb, calrsfs,mathtools}
\usepackage{amsfonts,mathrsfs, color, amsthm}
\usepackage{ url, booktabs}

\usepackage{bm}
\usepackage{dsfont}
\usepackage{enumitem}
\usepackage{subcaption}

\usepackage[nobysame]{amsrefs}

\BibSpec{article}{
+{}{\PrintAuthors} {author}
+{,}{ \textrm} {title}
+{.}{ \textit} {journal}
+{,}{ \textbf} {volume}
+{}{ \parenthesize} {date}
+{,}{ } {pages}
+{.}{ arXiv:} {eprint}
+{.}{} {transition}
}
\BibSpec{book}{
+{}{\PrintAuthors} {author}
+{,}{ \textit} {title}
+{.}{ \textrm} {series} 
+{,}{ Vol.} {volume}
+{.}{ } {publisher}
+{,}{ } {date}
+{.}{} {transition}
}

\usepackage[colorlinks=true]{hyperref}
\hypersetup{
    linkcolor=blue,         
    citecolor=red,        
    filecolor=blue,     
    urlcolor=cyan
}

\numberwithin{equation}{section}
\def\theequation{\arabic{section}.\arabic{equation}}
\newcommand{\be}{\begin{eqnarray}}
\newcommand{\ee}{\end{eqnarray}}
\newcommand{\ce}{\begin{eqnarray*}}
\newcommand{\de}{\end{eqnarray*}}
\newtheorem{theorem}{Theorem}[section]
\newtheorem{lemma}[theorem]{Lemma}
\newtheorem{remark}[theorem]{Remark}

\newtheorem{proposition}[theorem]{Proposition}

\newenvironment{proof of theorem 3.1}{{\it Proof of Theorem \ref{prop:higher}}.}{{\hfill 	
		$\square$\hskip - \parfillskip}}

\makeatletter

\newcommand{\Rmnum}[1]{\expandafter\@slowromancap\romannumeral #1@}
\makeatother

\newcommand{\Sn}{\mathbb S^n}

\newcommand{\eps}{\varepsilon}

\newcommand{\calO}{\mathcal O}
\newcommand{\binomnk}{\binom{n}{k}}

\def\cB{{\mathcal B}}

\def\cK{{\mathcal K}}

\def\mR{{\mathbb R}}
\def\mS{{\mathbb S}}

\def\a{\alpha}
\def\om{\omega}

\newcommand{\lam}{\lambda}
\def\la{\langle}
\def\ra{\rangle}

\def\({{\Big(}}
\def\){{\Big)}}

 \def\R{\mathbb R}    

\allowdisplaybreaks

\begin{document}
	
\title{Non-even $L^p$ Christoffel-Minkowski problem for $1<p<k+1$  
}
\author{Shanwei Ding, Guanghan Li, Denghui Wu, and Deping Ye}

\date{}

\maketitle

\begin{abstract}
This paper studies the unsolved non-even $L^p$ Christoffel--Minkowski problem associated with the $k$-th $L^p$ surface area measure for $1<p<k+1$. We first obtain smooth solutions to certain dual Christoffel--Minkowski type problems by degree theory. We then use an approximation argument to establish the solvability of this problem under a structural convexity condition for $1<p<k+1$, where the prescribed measure is not assumed to be even. Our approach yields a weak solution to a fully nonlinear partial differential equation associated with the $k$-th elementary symmetric function. Moreover, a structural condition satisfied by the densities of uniformly controlled convex bodies for sufficiently large $p$ is derived as well.

\end{abstract}

\setcounter{tocdepth}{2}

\section{Introduction}

The Minkowski problem \cites{M03,M97} is a central topic in convex geometry. It deals with prescribing the surface area measure of a convex body (i.e., a convex compact subset in $\mathbb{R}^{n+1}$ with nonempty interior). Its nontrivial $L^p$ extension, the $L^p$ Minkowski problem introduced by Lutwak \cite{LE}, aims to prescribe the $L^p$ surface area measure of a convex body. This measure is a Borel measure arising from the variational formula for volume with respect to the $L^p$-sum of convex bodies defined by Firey \cite{FWJ3}. The $L^p$ Minkowski problem has attracted significant attention, see Bianchi, B\"{o}r\"{o}czky, Colesanti, and Yang \cite{BBCY19}, B\"{o}r\"{o}czky, Lutwak, Yang and Zhang \cite{BLYZ}, Chen, Li, and Zhu \cite{CLZ19}, Lutwak \cite{LE} among others.  Under suitable regularity assumptions, the $L^p$ Minkowski problem reduces to a Monge-Amp\`ere equation, a fully nonlinear partial differential equation involving Gauss curvature. Consequently, techniques from partial differential equations play a substantial role in  proving the solvability of Minkowski type problems. Important contributions include, for example, B\"{o}r\"{o}czky and Guan \cite{BG25}, Chen, Li, and Zhu \cite{CLZ17}, Chou and Wang \cite{CW}, Guan and Lin \cite{GLP}, Guang, Li, and Wang \cite{GLW26}, Lu and Wang \cite{LW13},  Lutwak and Oliker \cite{LO}, and Sheng and Yi \cite{SY22}, among others. 

Analogous to the $L^p$ surface area measure, a variational formula for the quermassintegrals with respect to the $L^{p}$-sum of convex bodies naturally defines a new class of Borel measures on convex bodies \cite{LE}. These measures are called the $k$-th $L^p$ surface area measures, where $1 \leq k \leq n$. The problem to characterize the $k$-th $L^p$ surface area measure is the $L^p$ Christoffel-Minkowski problem (see Guan and Ma \cite{GM}, and Hu, Ma, and Shen \cite{HMS}). Under suitable regularity assumptions, this problem can be posed using a fully nonlinear partial differential equation involving the $k$-th elementary symmetric function of the principal radii of curvature. The $L^{p}$ Christoffel-Minkowski problem has recently been extended into the hyperbolic setting by Li and Xu \cite{LX22}. For further developments in this direction, please see Hu, Li, and Xu \cite{HLX24}, Luo and Wei \cite{LW25}, and Lei, Xu, and Zhou \cite{LXZ25} among others.

The $L^p$ Christoffel-Minkowski problem is much harder than the $L^p$ Minkowski problem, mainly because the variational approach that successfully solves the latter fails in the former. Following the breakthrough work by Guan and Ma \cite{GM}, techniques from partial differential equations have proven effective in studying the $L^p$ Christoffel-Minkowski problem. We now outline the $L^p$ Christoffel-Minkowski problem. 
For $1\leqslant k\leqslant n$, the $k$-th elementary symmetric function of $\lambda=(\lambda_1,\cdots,\lambda_n)$ is defined by
$$\sigma_k=\sigma_k(\lambda)=\sum_{1\leqslant i_1<\cdots<i_k\leqslant n}\lambda_{i_1}\cdots\lambda_{i_k}.$$ 
One can view $\sigma_k$ as a function on $n\times n$ positive semi-definite matrices as follows: if $A=[A_{ij}]$ is an $n\times n$ positive semi-definite matrix with eigenvalues $\lambda=(\lambda_1, \cdots, \lambda_n)$, then
\begin{equation*}
	\sigma_k(A)=\sigma_k(\lambda_1,\cdots,\lambda_n).
\end{equation*} 
If the prescribed measure has a density $\psi$ defined on $\mS^n$ and $p\geqslant 1$, then 
the $L^p$ Christoffel–Minkowski problem (corresponding to $1\leqslant k\leqslant n$) can be formulated by the following fully nonlinear partial differential equation:
\begin{equation}\label{1.1}
	\sigma_{k}(D^2u+ug_{\mS^n})=\psi u^{p-1}\ \text{ on } \ \mS^n.
\end{equation} Here, $\mS^n$ denotes the unit sphere in $\R^{n+1}$, $D$ is the covariant derivative with respect to the standard metric $g_{\mS^n}$ on $\mS^n$, and $u$ is the support function of the sought convex body. When $1\leqslant k<n$, the admissible solution to equation (\ref{1.1}), namely, a solution satisfying $\sigma_i(D^2u+ug_{\mS^n})>0$ for any $1\leq i\leq k$, need not be convex. Hereafter, we say that $u \in C^2(\mS^n)$ is convex (or strictly convex) if the matrix $D^2 u + u g_{\mS^n}$ is positive semi-definite (or positive definite). Hence, it is challenging to solve the $L^p$ Christoffel-Minkowski problem for $1\leqslant k<n$, and an essential step is to establish the convexity of solutions to \eqref{1.1}.

In their seminal paper \cite{GM}, Guan and Ma made a major advance on the Christoffel-Minkowski problem. They established a constant rank theorem applicable to \eqref{1.1} for $p=1$ under the condition that $\psi$ satisfies
\begin{equation}\label{psi}
D^2 \psi^{-\frac{1}{k+p-1}} + \psi^{-\frac{1}{k+p-1}}g_{\mS^n} \geqslant 0.
\end{equation}  Together with the necessary condition $\int_{\mS^n}x\psi(x)\,dx=o$, this gives existence of a strictly convex solution to \eqref{1.1} for $p=1$, unique up to translation.  For $p>1$, the constant rank theorem can also be established (see Hu, Ma, and Shen \cite{HMS}), and moreover, $C^2$ estimates hold for all $p$ \cites{GX,CH}. In light of these results, to solve \eqref{1.1} it suffices to establish a lower bound for the unknown function $u$ when $p > 1$. Such a lower bound was obtained directly via the maximum principle for  $p>k+1$ and an approximation argument for $p=k+1$ by \cite{HMS}.  For $1 < p < k+1$, if $u$ is even (and hence $\psi$ is even), the quantity $\max_{\mS^n} u - {\mathord{{\rm min}}}_{\mS^n} u$ admits a suitable upper bound, following from a refined gradient estimate due to Guan and Xia \cite{GX}. Thus, a suitable lower bound for $\max_{\mS^n} u$ can yield a positive lower bound for ${\mathord{{\rm min}}}_{\mS^n} u$. A new proof for $p=1$ was obtained in \cite{BIS23} by  Bryan,  Ivaki, and  Scheuer using a flow method. The equation (\ref{1.1}) was also studied by e.g.,  \cites{IM,SWM,DL23, Z}.

For $1<p<k+1$ and non-even densities, condition \eqref{psi} generally {\it cannot} guarantee that solutions to \eqref{1.1} are strictly positive (see, e.g., \cite[Proposition 5.1]{GX}). In this setting, a major obstacle is the lack of a uniform positive lower bound for $u$. Geometrically, this means that the origin may lie on the boundaries of the convex bodies enclosed by the solutions to \eqref{1.1}. It is our goal in this article to solve the weak formulation \eqref{1.3} stated below by an approximation argument. To achieve this goal, we first construct smooth, strictly convex approximating bodies containing the origin in their interiors, and then show that this sequence admits a subsequence converging to a full-dimensional convex body. Although the support function of the limit body may vanish, it can be checked that the limit still satisfies the required equation in the weak sense.

To state the result, let $\cK$ be the class of convex bodies in $\R^{n+1}$ containing the origin, and let $\cK_o$ be the subclass of those containing the origin in their interiors. For $K\in\cK$, denote $u_K$ the support function of $K$ given by $u_K(x)=\sup_{y\in K}\la x,y\ra$ for $ x\in \mS^n.$ The  weak measure formulation of the $L^p$ Christoffel-Minkowski problem  reads as follows:
\emph{Given a finite Borel measure $\mu$ on $\mS^n$, does there exist a convex body $K \in \cK$ such that
	\begin{equation}\label{1.3}
		dS_k(K,\cdot)=u_K^{p-1}\,d\mu,
	\end{equation}
	where $dS_k(K,\cdot)$ is the $k$-th surface area measure of $K$?}  If $K \in \cK$ has a $C^2$ support function, then $$dS_k(K,x)=\sigma_k(\lambda)\,dx:=\sigma_k(K,x)\,dx,$$  where $dx=d\mu_{\mS^n}(x)$ is the standard spherical measure on $\mS^n$. Thus, under suitable smoothness assumptions, problem \eqref{1.3} can reduce to equation \eqref{1.1}.  We say that $u \geqslant 0$ is a weak solution to \eqref{1.1} if it is the support function of some $K \in \cK$ satisfying \eqref{1.3} with $d\mu = \psi\, dx$.

Our main result in this paper is summarized in the next theorem.

\begin{theorem}\label{t1.1}
	Let $0<\psi\in C^\infty(\mS^n)$ and $1\leqslant k<n$. If $1<p<k+1$ and $D^2\psi^{-\frac{1}{k+p-1}}+\psi^{-\frac{1}{k+p-1}}g_{\mS^n}$ is positive semi-definite, there is a unique convex body $K\in\cK$ satisfying (\ref{1.3}) with $d\mu=\psi dx$. Moreover, $K$ is an origin-symmetric convex body with a smooth boundary if $\psi$ is even.
\end{theorem}

As noted above, in the non-even case, Theorem \ref{t1.1} does not assert that the origin lies in the interior of $K$, see Remark \ref{rem:boundary-origin} for an example. Consequently, the central task of the proof is to verify that the limit nevertheless has nonempty interior. This differs from the even case, where the origin always lies in the interior of $K$, and thus a smooth, strictly convex solution can be obtained using the regularity and constant rank theorem.

We now describe the approximation used in the proof. For $K\in\cK_o$, let $\bm\alpha^*$ be the reverse radial Gauss map defined in \eqref{alpha-1}, and let $\rho\circ\bm\alpha^*$ be as in \eqref{rho--1}. We introduce a regularizing factor $\phi_\varepsilon$ near the origin and solve a family of $L^p$ dual Christoffel--Minkowski-type equations. The required existence and uniform estimates appear below.
 
\begin{theorem}\label{t3.6}
Let $1<p<q\leqslant k+1$, $1\leqslant k<n$, and let $\varepsilon>0$ be sufficiently small. Choose a smooth,  nondecreasing function $\phi_\varepsilon:(0,\infty)\to(0,\infty)$ such that
\begin{equation}\label{tphi}
\phi_\varepsilon(s)=
\begin{cases}
s^{k+1-q},&s\geqslant2\varepsilon,\\
s^{k+1+\varepsilon-p},&0<s\leqslant\varepsilon.
\end{cases}
\end{equation}
Let $\psi\in C^\infty(\mS^n)$ be positive and satisfy \eqref{psi}. Then there exists $K_\varepsilon\in\cK_o$ whose support function $u_{K_\varepsilon}$ is a positive, smooth, and strictly convex solution to
\begin{equation}\label{dual eq}
\sigma_k(D^2u(x)+u(x)g_{\mS^n})
=\psi(x)u^{p-1}(x)\phi_\varepsilon
\big(\rho\circ\bm\alpha^*(x)\big)\ \text{ for } \ x\in\mS^n.
\end{equation}
Moreover,
\begin{equation}\label{maxu}
\frac1C\leqslant\max_{\mS^n}u_{K_\varepsilon}\leqslant C,
\end{equation}
where $C$ depends only on $n,k,p,q$, $\psi$, and is independent of $\varepsilon$. If, in addition, $\psi$ is even, then $K_\varepsilon$ is origin-symmetric.
\end{theorem}

For convenience,  the subscript/superscript $\varepsilon$ will often be omitted when no confusion arises. The introduction of $\phi_\varepsilon$ ensures that \eqref{dual eq} admits positive solutions for $u$. This enables us to apply an approximation argument to obtain a weak solution to \eqref{1.1} under the condition \eqref{psi}. Note that, without a suitable monotone functional, it seems difficult to use a flow with a global forcing term to solve the dual Christoffel–Minkowski type problem. Flows without a global forcing term, such as those in \cites{DL23,DL4}, can solve equation~\eqref{dual eq}, but fail to give the first inequality in \eqref{maxu}. Therefore, we use the degree theory developed by Li \cite{L89} to prove Theorem \ref{t3.6}. After that, we take $q=k+1$ and let $\varepsilon\to0$ to derive Theorem \ref{t1.1}. By the upper estimate in \eqref{maxu}, a subsequence of $\{K_{\varepsilon}\}_{\varepsilon>0}$ converges to a compact convex set. The lower estimate in \eqref{maxu} ensures that this subsequence does not converge to the origin. A separate argument excludes lower-dimensional limits. Passing to the limit in the measure identity, we obtain the desired result.

Finding necessary conditions for the solvability of the $L^p$ Christoffel--Minkowski problem remains an open problem in general. So far, this has been done only for rotationally symmetric data \cites{FW,MU,BHO}. Moreover, if $\psi$ is rotationally symmetric but does not satisfy \eqref{psi}, solutions to the $L^p$ Christoffel--Minkowski flow may lose smoothness when $p>1-k$ \cite{IM}. Our next result provides a local necessary condition for the solvability of the $L^p$ Christoffel-Minkowski problem for $p$ big enough. Throughout the paper, $\mathcal{K}^{4}_{o,+}$ denotes the class of convex bodies with $C^4$ boundary, strictly positive curvature, and containing the origin in their interior. Let $\cB_{\Lambda}\subset\mathcal{K}^{4}_{o,+}$ be a nonempty family of convex bodies for which there is a constant $C_\Lambda>0$, depending only on $n,k,\Lambda$, such that every $K\in\cB_\Lambda$ satisfies
\begin{equation*}
\lVert u_K\rVert_{C^4}\leqslant C_\Lambda, \ \
u_K\geqslant\frac1{C_\Lambda},\ \ \mathrm{and} \ \
D^2u_K+u_Kg_{\mS^n}
\geqslant\frac1{C_\Lambda}g_{\mS^n}.
\end{equation*}
   
\begin{theorem}\label{t1.4}
 For any $\cB_\Lambda$, there exists $p_\Lambda>1$, depending only on $n,k$, and $C_\Lambda$, such that, for every $p\geqslant p_\Lambda$ and $K\in\cB_\Lambda$, the density  
$f_{K,p}=u_K^{1-p}\sigma_k(D^2u_K+u_Kg_{\mS^n})$
 satisfies
\begin{equation*}
D^2f_{K,p}^{-\frac1{p+k-1}}
+f_{K,p}^{-\frac1{p+k-1}}g_{\mS^n}>0.
\end{equation*} 
\end{theorem} This result is part of Theorem \ref{t1.4-1}, where a quantitative argument is also provided.  The rest of the paper is organized as follows.  In Section \ref{section-2}, we collect notation and known results. In Section \ref{sec:apriori}, we establish the a priori estimates and constant rank theorem for \eqref{dual eq}. In Subsection \ref{subsection-5.1}, we prove Theorem \ref{t3.6} by degree theory, and then prove Theorem \ref{t1.1} by the approximation described above. In Subsection \ref{subsection-5.2}, we prove Theorem \ref{t1.4-1}. Finally, in Appendix \ref{app:semidefinite-extension}, we show that
the uniform positive-definiteness assumption in Theorem \ref{t1.4-1} cannot, in general, be replaced by weaker conditions.

\section{Preliminaries and Background}\label{section-2} 
 Here, we recall elementary notions and results for hypersurfaces in $\mR^{n+1}$. Let $n\geqslant 2$ be a positive integer. We are working on $\R^{n+1}$, the $(n+1)$-dimensional Euclidean space with $\langle x, y\rangle $ being the inner product of $x, y\in \R^{n+1}$. By $|x|$ we mean the Euclidean norm of $x\in \R^{n+1}$. Denote by $\mS^n$ the unit sphere of $\R^{n+1}$, namely, $\mS^n=\{x\in \R^{n+1}: |x|=1\}.$ Let $e_1,\cdot\cdot\cdot,e_n$ be a smooth local orthonormal frame field on $\mS^n$. Let $D$ denote the covariant derivative with respect to the standard metric $g_{\mS^n}=[\delta_{ij}]$ on $\mS^n$ under above smooth local orthonormal frame field. Hereafter, $I=[\delta_{ij}]$ denotes the identity matrix. 

A function $u\in C^2(\Sn)$ is called \emph{convex} if $W_u:=D^2u+uI\geqslant0$ and is \emph{strictly convex} if $W_u>0$. Recall that $W_u>0$ on $\Sn$ for $0\leqslant u\in C^2(\Sn)$ if and only if there is a unique convex body $K\subset\R^{n+1}$ with a $C^2$ boundary and positive Gauss curvature whose support function is $u$ \cite{SR}. Here a subset $K\subset\R^{n+1}$ is called a convex body if it is convex, compact, and has nonempty interior. Therefore, the central problem of this paper, equation \eqref{1.1}, is not merely an analytic equation, but also admits a geometric interpretation. Since the approximation argument relies essentially on this geometric viewpoint, we begin by introducing the necessary preliminaries from convex geometry. 

Denote $\cK$ the class of convex bodies in $\R^{n+1}$ containing the origin, and   $\cK_o$  the subclass of those containing the origin in their interiors. Let $K\in\cK_o$ have a smooth boundary $M=\partial K$ with positive Gauss curvature. Then $M$ can be parametrized by its inverse Gauss map $X:\mS^n\to M$. Moreover, \begin{align} 
u(x)=\sup_{y\in M}\la x,y\ra\ \ \mathrm{for} \ \ x\in \mS^n, \label{support-1-M} \end{align} defines a positive function on $\mS^n$, which will be called the support function of $M$ or the support function of the convex body enclosed by $M$. It can be extended to a function defined on $\R^{n+1}$  by $u(rx)=ru(x)>0$ for all $r>0$ and $x\in \mS^{n}.$  As $M$ is strictly convex, there is a  unique $y(x)\in M$
 such that $u(x)=\la x, y(x)\ra$. Clearly $y(x)=X(x)$ and $x$ is the unit outer normal vector (of $M$) at $y(x)\in M$. For simplicity, write $X$ for $X(x)$, $x\in \mS^n$, and $\nu(y)$ to denote the unit outer normal vector (of $M$) at $y\in M$.
 Alternatively, the hypersurface $M$ can be represented by its radial function $\rho:\mS^n\to(0,\infty)$, characterized by $\rho(\xi)\xi\in M$. In other words, if $y\in M$, then $\xi=\frac{y}{|y|}$ and $\rho(\xi)=|y|.$ Let $\bm\alpha:\mS^n\rightarrow \mS^n$ be the radial Gauss map and $\bm\alpha^*$ be its reverse. Then, 
 \begin{equation}\label{alpha-1}
\bm\alpha(\xi)=\nu(\rho(\xi)\xi)\ \ \mathrm{and} \ \ \bm\alpha^*(x)=\frac{X(x)}{|X(x)|}\ \ \ \mathrm{for} \ \ x, \xi \in \mS^n.
 \end{equation} For $x\in \mS^n,$
\begin{equation}\label{rho--1}
X(x)=Du(x)+x u(x)\quad \mathrm{and} \quad\rho(\bm\alpha^*(x))=|X(x)|=\sqrt{u(x)^2+|Du(x)|^2}, 
\end{equation}
where $D$ denotes the covariant derivative with respect to the standard metric $g_{\mS^n}=[\delta_{ij}]$ on $\mS^n$ under above smooth local orthonormal frame field.

 The second fundamental form of $M$ is denoted by  $h_{ij}$ and its inverse is denoted by $h^{ij}$. Recall that $h_{ij}=D_iD_ju+u\delta_{ij}$ (see e.g., Urbas \cite{UJ} for details). From the Gauss-Weingarten relations $D_ix=h_{ik}g^{kl}D_lX$, one gets 
$$\delta_{ij}=\la D_ix,D_jx\ra=h_{ik}g^{kl}h_{jm}g^{ms}\la D_lX,D_sX\ra=h_{ik}g^{kl}h_{jl},$$
where $g_{ij}$ is the induced metric of $M$, and  $g^{ij}$  is its inverse, namely, the inverse of the induced metric of $M$.
As $M$ is strictly convex, $h_{ij}$ is invertible, and hence $g_{ij}=h_{ik}h_{jk}$. The matrix of the principal radii of curvature is
\begin{equation}\label{bij}
b_{ij}=h^{ik}g_{kj}=h_{ij}=D_{ij}^2u+u\delta_{ij}=[D^2u+uI]_{ij}=[W_u]_{ij}.
\end{equation}  Its eigenvalues $0<\lambda_1\leqslant\cdots\leqslant\lambda_n$ are the principal radii of curvature of $M$. Let $$\lambda=\lambda(W_u)=(\lambda_1,\ldots,\lambda_n),$$ and let $\sigma_k(\lambda)=\sum_{1\leqslant i_1<\cdots<i_k\leqslant n}\lambda_{i_1}\cdots\lambda_{i_k}$ be the $k$-th elementary symmetric function of $\lambda$. Note that $\sigma_k$ can be viewed as a function of a matrix variable as follows: 
\begin{equation*}
	\sigma_k(D^2u+uI)=\sigma_k(\lam_1,\cdots,\lam_n).
\end{equation*} Let  $u_K\in C^2(\mS^n)$ be the support function of a convex body $K$. For convenience, we also use $$\sigma_k(K,x):=\sigma_k(D^2u_K(x)+u_K(x)I) \ \ \mathrm{for}\ \ x\in\mS^n.$$ Then,  $\frac{\partial \sigma_k}{\partial\lam_1},\cdots,\frac{\partial \sigma_k}{\partial\lam_n}$ are 
 the eigenvalues of the matrix $$[\sigma_k^{ij}]=\bigg[\frac{\partial \sigma_k}{\partial (D^2_{ij}u+u\delta_{ij})}\bigg].$$

For a smooth strictly convex support function
$u$ and $1\leqslant k<n$, one has Minkowski's integral formula
\begin{equation}\label{eq:minkowski-integral}
	\int_{\Sn}u\,\sigma_k(W_u)dx
	=\frac{k+1}{n-k}\int_{\Sn}\sigma_{k+1}(W_u)dx.
\end{equation}
Combining with \eqref{eq:minkowski-integral}, the Alexandrov-Fenchel inequality \cite{SR}, applied with the unit ball as the remaining
mixed-volume arguments, yields
\begin{equation}\label{eq:af}
	\int_{\Sn}u\,\sigma_k(W_u)dx
=\frac{k+1}{n-k}\int_{\Sn}\sigma_{k+1}(W_u)dx
	\leqslant C(n,k)
	\left(\int_{\Sn}\sigma_k(W_u)dx\right)^{(k+1)/k}.
\end{equation}
 
\vskip 2mm The following result is needed, and a proof appears in \cite{CL21}.

\begin{lemma}\label{l2.2}
Let $M$ be a smooth, closed, and strictly convex hypersurface that encloses the origin. Let $u$ and $\rho$ be its support and radial functions. Choose $x_{\max},\xi_{{\mathord{{\rm min}}}}\in\mS^n$ such that $u(x_{\max})=\max_{\mS^n}u$ and $\rho(\xi_{{\mathord{{\rm min}}}})={\mathord{{\rm min}}}_{\mS^n}\rho$. Then,
\begin{align}
\max_{\mS^n}u&=\max_{\mS^n}\rho\quad \mathrm{and}\quad {\mathord{{\rm min}}}_{\mS^n}u={\mathord{{\rm min}}}_{\mS^n}\rho,\notag\\
u(x) & \geqslant  u(x_{\max})\langle x,  x_{\max}\rangle  \ \ \mathrm{for\ any}\ \  x\in\mS^n,\label{2.6}\\
\rho(\xi_{{\mathord{{\rm min}}}})&\geqslant\rho(\xi)\la\xi,\xi_{{\mathord{{\rm min}}}}\ra  \ \ \mathrm{for\ any}\ \  \xi\in\mS^n.\notag
\end{align}
\end{lemma}

	  We will solve equation \eqref{1.3} via an approximation argument. A sequence of convex bodies $\{K_i\}_{i\geqslant1}$ converges to $K_0$ in the Hausdorff metric if and only if $u_{K_i}$ converges to $u_{K_0}$ uniformly on $\mS^n$. We shall need Blaschke’s selection theorem: {\em every bounded sequence of convex bodies has a subsequence that converges, in the Hausdorff metric, to a compact convex set.}  As the limit set may be a lower-dimensional compact convex set, we  require properties of such sets. Let $K$ be a compact convex set contained in a proper subspace $E\subset \R^{n+1}$. By $S_k(K,\cdot)$ we mean the $k$-th area measure of $K$ when it is regarded as a compact convex set in $\mathbb R^{n+1}$. To distinguish it from $S_k(K,\cdot)$, write $d=\dim E$ and use $S_k^E(K,\cdot)$ for $0\leqslant k\leqslant d-1$. These fixed dimensional factors preserve translation invariance and weak continuity. Similarly, where the principal radii are defined, the corresponding elementary symmetric function of order $k$ is denoted by $\sigma_k^E(K,\cdot)$. The absolutely continuous part of $S_k^E(K,\cdot)$ has Radon--Nikodym density $\sigma_k^E(K,\cdot)$ with respect to spherical measure on $E\cap\Sn$.

The following result can be found, for example, in \cite[Corollary 4.1]{HW} and \cite[Chapter 4]{SR}.
\begin{theorem}\label{t2.4}
For $k=0,\cdots,n$, the mapping $K\mapsto S_k(K,\cdot)$ on the set of all nonempty compact convex sets in $\mR^{n+1}$ is
translation invariant and continuous.
\end{theorem}

Let $w\in \mS^n$ be fixed. For $x\in \mS^n\setminus\{\pm w\},$ define
$$\widetilde{x}=\frac{P_{w^\perp}x}{|P_{w^\perp}x|},$$
where $P_{w^\perp}$ denotes orthogonal projection onto $w^{\perp}=\{z\in \R^{n+1}: \langle z, w\rangle =0\}.$

\begin{proposition}\cite[Proposition 5.5]{PS}\label{p2.5}
Fix $k\in\{1,\dots,n-1\}$ and assume that $K\subseteq w^{\bot}$ (for some $w\in\mS^n$) is a compact convex set in $w^{\bot}$. Let $x\in\mS^n\setminus\{\pm w\}$ be a point such that $[D^2u_K(\tilde{x})+u_K(\tilde{x})I]$ is well defined. Then, $[D^2u_K(x)+u_K(x)I]$ is also well defined and the following identity holds 
	\begin{equation*}\sigma_k(K,x)=\frac{1}{\langle x,\tilde{x}\rangle^k}\sigma_k^{w^{\perp}}(K,\tilde{x}).\end{equation*}
\end{proposition}

\section{The a priori estimates and constant rank theorem}\label{sec:apriori}
As noted earlier,  we analyze the following equation 
\begin{equation}\label{eq:general-equation}
	\sigma_k(W_u)=\zeta(x)u^{p-1}\phi_\eps(\rho),
\end{equation}
where $\zeta\in C^\infty(\Sn)$ is positive, $\rho=\sqrt{u^2+|Du|^2}$, and $\phi_\eps$ is defined in \eqref{tphi}.
All estimates in this section are for positive smooth strictly convex solutions of \eqref{eq:general-equation}. The main conclusion is:
\begin{theorem}\label{prop:higher}
	Fix $\eps>0$ and $0<\alpha<1$.  Let $u$ be a positive smooth strictly convex solution of
	$$
	\sigma_k(W_u)=\zeta(x)u^{p-1}\phi_\eps(\rho).
	$$
	Then, for each integer $m\geqslant2$, there exists a positive constant $C$ depending on $n,k,m,\a,\eps,p,q,\zeta$  and the chosen regularizer $\phi_\eps$, such that
	$$
	\|u\|_{C^{m,\alpha}(\Sn)}\leqslant C.
	$$
\end{theorem}

We now proceed to establish the necessary a priori estimates.

\begin{lemma}\label{lem:upper}
	There exists a constant $C$, depending only on
	$n,k,p,q,\zeta$, such that every positive smooth strictly convex solution of
	\eqref{eq:general-equation} satisfies
	$$
	\max_{\Sn}u\leqslant C.
	$$
\end{lemma}

\begin{proof}
	Let $R=\max_{\Sn}u$ and choose $x_R$ such that $u(x_R)=R$.  If $R<4\eps$, then
	$R<1$ because $\eps$ is sufficiently small.
Thus, we assume $R\geqslant 4\varepsilon$  henceforth.
	
	By Lemma \ref{l2.2},
	$$
	u\geqslant R/2
	\quad\hbox{on}\quad
	\Omega_R=\{x\in\Sn:\langle x,x_R\rangle\geqslant1/2\}.
	$$
	On this cap, $\rho\geqslant u\geqslant R/2\geqslant2\eps$, so $\phi_\eps(\rho)=\rho^{k+1-q}$.  Therefore
	\begin{equation}\label{eq:I-lower}
\int_{\Sn}\zeta u^p\phi_\eps(\rho)dx
		\geqslant
		2^{q-p-k-1}|\Omega_R|\,{\mathord{{\rm min}}}_{\Sn}\zeta\,R^{k+1+p-q}
		\geqslant CR^{k+1+p-q}.
	\end{equation}
	Using the equation, \eqref{eq:minkowski-integral}, and \eqref{eq:af},
	\begin{align*}
\int_{\Sn}\zeta u^p\phi_\eps(\rho)dx=
		\int_{\Sn}u\,\sigma_k(W_u)dx\leqslant
		C
		\left(\int_{\Sn}\sigma_k(W_u)dx\right)^{(k+1)/k}  =
		C
		\left(\int_{\Sn}\zeta u^{p-1}\phi_\eps(\rho)dx\right)^{(k+1)/k}.
	\end{align*} 
	H\"older's inequality gives
	\begin{align*}
		\int_{\Sn}\zeta u^{p-1}\phi_\eps(\rho)dx
		&=
		\int_{\Sn}
		\bigl(\zeta u^p\phi_\eps(\rho)\bigr)^{(p-1)/p}
		\bigl(\zeta\phi_\eps(\rho)\bigr)^{1/p}dx                             \\
		&\leqslant
	\(\int_{\Sn}\zeta u^p\phi_\eps(\rho)dx\)^{(p-1)/p} \left(\int_{\Sn}\zeta\phi_\eps(\rho)dx\right)^{1/p}                    \\
		&\leqslant
		C \(\int_{\Sn}\zeta u^p\phi_\eps(\rho)dx\)^{(p-1)/p}R^\frac{k+1-q}{p},
	\end{align*}
	 where we used $\rho\leqslant R$ and the bound
$\phi_\eps(s)\leqslant R^{k+1-q}$ for $0<s\leqslant R$, which follows from \eqref{tphi} and the assumptions on monotonicity. Consequently,
	$$
\int_{\Sn}\zeta u^p\phi_\eps(\rho)dx\leqslant C \(\int_{\Sn}\zeta u^p\phi_\eps(\rho)dx\)^\frac{(p-1)(k+1)}{pk} R^\frac{(k+1-q)(k+1)}{pk}.
	$$
	Since $1<p<q\leqslant k+1$, one has $\frac{(p-1)(k+1)}{pk}<1$.  Thus $\int_{\Sn}\zeta u^p\phi_\eps(\rho)dx\leqslant CR^{\frac{k+1-q}{k+1-p}(k+1)}$, and
	\eqref{eq:I-lower} gives $R\leqslant C$.
\end{proof}

\begin{lemma}\label{lem:fixed-min}
	Fix $\eps>0$.
	Let $u$ be a positive smooth strictly
	convex solution of \eqref{eq:general-equation}.  Then
	$$
	{\mathord{{\rm min}}}_{\Sn}u\geqslant C_\eps>0,
	$$
	where $C_\eps$ depends on $n,k,p,\zeta,\eps$.
\end{lemma}

\begin{proof}
	Let $r={\mathord{{\rm min}}}_{\Sn}u$ and let $x_r$ be a minimum point.  Then
	$D u(x_r)=0$ and $W_u(x_r)\geqslant rI$.  Hence
	$$
	\binomnk r^k
	\leqslant
	\sigma_k(W_u(x_r))
	=
	\zeta(x_r)r^{p-1}\phi_\eps(r),
	$$
    where $\binomnk=\frac{n!}{k!(n-k)!}$.
	If $r\geqslant\eps$, then this proof is done.  If $0<r<\eps$, then
	$\phi_\eps(r)=r^{k+1+\eps-p}$, and therefore
	$$
	\binomnk r^k
	\leqslant
	\max_{\Sn}\zeta r^{k+\eps}.
	$$
Then,
	$$
	r\geqslant
		\left(\frac{\binomnk}{\max_{\Sn}\zeta}\right)^{1/\eps}.
	$$
Consequently, one may take
\begin{equation*}
C_\eps={\mathord{{\rm min}}}\left\{\eps,
\left(\frac{\binomnk}{\max_{\Sn}\zeta}\right)^{1/\eps}\right\}>0.
\end{equation*} This completes the proof. 
\end{proof}

The idea of the following important inequality comes from \cite{BIS3}.  A function $F$ is called inverse concave on the
positive definite cone if
$G(A)=\frac{1}{F(A^{-1})}$
is concave for $A>0$. A symmetric $(0,2)$-tensor field $A$ on $M$ is called a Codazzi tensor if $D_i A_{jk}=D_j A_{ik}$
for all indices $i,j,k$.

\begin{lemma}
	\label{lem:inverse-concavity}
Let $h$ be a smooth nonnegative Codazzi tensor on $\Sn$ with
	$\sigma_k(h)>0$, and $F=\sigma_k^\frac{1}{k}$.
	At a point $x_0$, choose an orthonormal frame diagonalizing $h$,
	and write
	\[
	0\leqslant \lambda_1=\cdots=\lambda_d
	<\lambda_{d+1}\leqslant\cdots\leqslant\lambda_n.
	\]
	If a smooth function $\vartheta$ touches $\lambda_1$ from below
	at $x_0$, then
	\begin{equation}\label{eq:inverse-concavity-contact}
		-F^{ij,ml}D_1h_{ij}D_1h_{ml}
		-2\sum_{i=1}^n\sum_{l>d}
		\frac{F^{ii}}{\lambda_l-\lambda_1}(D_ih_{1l})^2
		\leqslant
		-\frac{2}{F}|D_1F|^2+C|D\vartheta|
	\end{equation}
	at $x_0$.
	Here $C$ may depend on local bounds for $Dh$, the first two
	derivatives of $F$, and $F^{-1}$.
\end{lemma}

\begin{proof}
	All quantities below are evaluated at $x_0$ unless otherwise
	indicated. 
	Since $\vartheta$ touches $\lambda_1$ from below at $x_0$,
	\[
	\vartheta(x)\leqslant\lambda_1(x)
	\ \ \mathrm{near} \ \  x_0 \ \ \mathrm{and} \ \  
	\vartheta(x_0)=\lambda_1(x_0).
	\]
By \cite[Lemma 5]{BCD}, we have
	\begin{equation}\label{eq:inverse-concavity-contact-identities}
		D_ah_{ml}=D_a\vartheta\,\delta_{ml} \ \ \mathrm{for}\ \  m,l\leqslant d.
	\end{equation}
	
	For convenience, let
	\[
	B_{ij}=D_1h_{ij} \ \ \mathrm{and} \ \ 
	\widehat B_{ij}=
	\begin{cases}
		B_{ij},&i,j>d,\\
		0,&\text{otherwise}.
	\end{cases}
	\]
	By symmetry of $h$ and the Codazzi identity, $Dh$ is totally
	symmetric. Hence, if $i\leqslant d$, then
	\[
	B_{ij}=D_1h_{ij}
	=D_jh_{1i}
	=D_j\vartheta\,\delta_{1i},
	\]
	where the last equality follows from
	\eqref{eq:inverse-concavity-contact-identities}.
	Since $B$ is symmetric,
	\begin{align*}
		|B-\widehat B|^2
		=\sum_{\substack{i,j\\i\leqslant d\ \text{or}\ j\leqslant d}}
		B_{ij}^2\leqslant
		2\sum_{i\leqslant d}\sum_{j=1}^n B_{ij}^2=2\sum_{j=1}^n(D_j\vartheta)^2.
	\end{align*}
	Therefore,
	\begin{equation}\label{eq:inverse-concavity-truncation}
		|B-\widehat B|\leqslant\sqrt{2}\,|D\vartheta| \ \ \mathrm{and} \ \ 
		|\widehat B|\leqslant|B|\leqslant|Dh|.
	\end{equation}
	
Let $A=\operatorname{diag}(\mu_1,\ldots,\mu_n)>0$ and $X$ be any symmetric matrix.  By \cite[(3.49)]{UJ}, we have
	\begin{equation}\label{eq:inverse-concavity-diagonal}
		-F^{ij,ml}(A)X_{ij}X_{ml}
		-2\sum_{i,l=1}^n\frac{F^{ii}(A)}{\mu_l}X_{il}^2
		\leqslant
		-\frac{2}{F(A)}
		\bigl(F^{ij}(A)X_{ij}\bigr)^2.
	\end{equation}
	Apply this inequality with
	\[
	A=h+\tau I \ \ \mathrm{and} \ \   X=\widehat B \ \ \mathrm{for} \ \ 
	  \tau>0.
	\]
	By the definition of $\widehat B$, this gives
	\begin{align*}
		&-F^{ij,ml}(h+\tau I)\widehat B_{ij}\widehat B_{ml}
		-2\sum_{i,l>d}
		\frac{F^{ii}(h+\tau I)}{\lambda_l+\tau}
		\widehat B_{il}^2\leqslant
		-\frac{2}{F(h+\tau I)}
		\bigl(F^{ij}(h+\tau I)\widehat B_{ij}\bigr)^2.
	\end{align*}
	The assumption $\sigma_k(h)>0$ implies that $F$ is smooth
	in a neighborhood of $h$. Moreover, $
	\lambda_l>\lambda_1\geqslant0 $ for $l>d.$ 
	We therefore let $\tau\downarrow0$ to obtain
	\begin{equation}\label{eq:inverse-concavity-truncated}
		-F^{ij,ml}\widehat B_{ij}\widehat B_{ml}
		-2\sum_{i,l>d}\frac{F^{ii}}{\lambda_l}\widehat B_{il}^2
		\leqslant
		-\frac{2}{F}\bigl(F^{ij}\widehat B_{ij}\bigr)^2.
	\end{equation}
	In particular, this inequality remains valid when
	$\lambda_1=0$.

	Let $M,L_1,L_2$ be local bounds such that
	\[
	|Dh|\leqslant M,
	\ \
	\|DF\|\leqslant L_1, \ \ \mathrm{and} \ \  
	\|D^2F\|\leqslant L_2,
	\]
	where the derivative norms are induced by the matrix norm.
	By \eqref{eq:inverse-concavity-truncation},
	\begin{align*}
		\left|
		D^2F[B,B]-D^2F[\widehat B,\widehat B]
		\right|
		=&
		\left|
		D^2F[B-\widehat B,B]+D^2F[\widehat B,B-\widehat B]
		\right|\\
		\leqslant&
		L_2\bigl(|B|+|\widehat B|\bigr)|B-\widehat B| 
		\leqslant 
		2\sqrt{2}\,L_2M|D\vartheta|.
	\end{align*}
	Similarly, one can prove that 
	\begin{align*}
		\left|
		\bigl(DF[B]\bigr)^2
		-\bigl(DF[\widehat B]\bigr)^2
		\right|
		=&
		\left|
		DF[B-\widehat B]\bigl(DF[B]+DF[\widehat B]\bigr)
		\right|\\
	\leqslant&
		L_1^2|B-\widehat B|\bigl(|B|+|\widehat B|\bigr) 
	\leqslant 
		2\sqrt{2}\,L_1^2M|D\vartheta|.
	\end{align*}
	Substituting these estimates into
	\eqref{eq:inverse-concavity-truncated}, we find
	\begin{equation}\label{eq:inverse-concavity-error-estimate}
		-F^{ij,ml}B_{ij}B_{ml}
		-2\sum_{i,l>d}\frac{F^{ii}}{\lambda_l}B_{il}^2
		\leqslant
		-\frac{2}{F}\bigl(F^{ij}B_{ij}\bigr)^2
		+C|D\vartheta|,
	\end{equation}
	where one can take $C=2\sqrt{2}\,L_2M
	+4\sqrt{2}\,F^{-1}L_1^2M.$
Note that $
	0<\lambda_l-\lambda_1\leqslant\lambda_l$ for  $l>d.$ 	Using Codazzi once more, we have $D_ih_{1l}=D_1h_{il}=B_{il}.$ Consequently,
	\begin{align*}
		-2\sum_{i=1}^n\sum_{l>d}
		\frac{F^{ii}}{\lambda_l-\lambda_1}(D_ih_{1l})^2
		=
		-2\sum_{i=1}^n\sum_{l>d}
		\frac{F^{ii}}{\lambda_l-\lambda_1}B_{il}^2
		\leqslant
		-2\sum_{i,l>d}
		\frac{F^{ii}}{\lambda_l-\lambda_1}B_{il}^2
		\leqslant-2\sum_{i,l>d}\frac{F^{ii}}{\lambda_l}B_{il}^2.
	\end{align*}
	Finally, the chain rule gives $
	F^{ij}B_{ij}=F^{ij}D_1h_{ij}=D_1F.$
	Combining these observations with
	\eqref{eq:inverse-concavity-error-estimate}, we conclude that
	\[
	-F^{ij,ml}D_1h_{ij}D_1h_{ml}
	-2\sum_{i=1}^n\sum_{l>d}
	\frac{F^{ii}}{\lambda_l-\lambda_1}(D_ih_{1l})^2
	\leqslant
	-\frac{2}{F}|D_1F|^2+C|D\vartheta|.
	\] This completes the proof. 
\end{proof}
 
The following constant rank theorem ensures the strict convexity of solutions to \eqref{eq:general-equation} when $1\leqslant k<n$.
Our proof follows the idea in \cite{BIS3}. 

\begin{theorem}\label{t3.7}
	Let $1\leqslant k<n$ and $p\geqslant1$. Let $\Phi:(0,+\infty)\rightarrow(0,+\infty)$ be a smooth function. Assume that $u(x)$ is a positive and smooth solution of
	\begin{equation*}
		\sigma_k(D^2u+uI)=\zeta u^{p-1}\Phi(\sqrt{u^2+|Du|^2})
	\end{equation*}
	with $D^2u+uI\geqslant0$ on $\mS^n$. Let $\zeta(x)>0$ be a smooth function on $\mS^n$ with  $$D^2\zeta^{-\frac{1}{k+p-1}}+\zeta^{-\frac{1}{k+p-1}}I\geqslant0.$$ Then it holds that $D^2u+uI>0$ on $\mS^n$.
\end{theorem}
\begin{proof}
	Write $h_{ij}=(W_u)_{ij}$ and let
	\begin{equation*}
		F([h_{ij}])=\sigma_k^\frac{1}{k}([h_{ij}])=\zeta^\frac{1}{k} u^\frac{p-1}{k}\Phi^\frac{1}{k}(\sqrt{u^2+|Du|^2}):=\widetilde\zeta  u^{\widetilde p}\,\widetilde \Phi(\rho).
	\end{equation*}
	Firstly, we shall derive an inequality for $\lam_1$ in the viscosity sense. Let $\varphi$ be a smooth function satisfying $\lam_1\geqslant\varphi$ in an open neighborhood of a fixed point $x_0\in\mS^n$ and $\lam_1=\varphi$ at $x_0$. We may choose a frame in which $h_{ij}$ and $F^{ij}$ are diagonal at $x_0$. Let $d$ be the multiplicity of the smallest eigenvalue $\lam_1$ of $h_{ij}$ at $x_0$, i.e.,
	\begin{equation*}
		\lam_1=\cdots=\lam_d<\lam_{d+1}\leqslant\cdots\leqslant \lam_n.
	\end{equation*} It follows from \cite[Lemma 5]{BCD} that  
\begin{equation}\label{gredient}
\begin{array}{rl}
D_i h_{ml}=D_i\varphi\,\delta_{ml},
& \text{for all } 1\leqslant m,l\leqslant d,\\[8pt]
D_iD_i\varphi \leqslant D_iD_i h_{11}
-2\displaystyle\sum_{l>d}
\frac{(D_i h_{1l})^2}{\lambda_l-\lambda_1},
& \text{for all } 1\leqslant i\leqslant n.
\end{array}
\end{equation} The Ricci identity on $\mS^n$, together with \eqref{gredient}, gives
	\begin{align}
		F^{ij}D_{j}D_{i}\varphi\leqslant& F^{ii}D_{i}D_{i}h_{11}-2\sum_{l>d}\frac{F^{ii}}{\lam_l-\lam_1}(D_ih_{1l})^2\nonumber\\
		=&D_{1}D_{1}F-F^{ij,ml}D_1h_{ij}D_1h_{ml}-F+\lam_1F^{ii}-2\sum_{l>d}\frac{F^{ii}}{\lam_l-\lam_1}(D_ih_{1l})^2.\label{F}
	\end{align}
	Lemma \ref{lem:inverse-concavity} gives \eqref{eq:inverse-concavity-contact} at the contact point, including when $\lambda_1=0$.
Combining  \eqref{eq:inverse-concavity-contact} and \eqref{F}, at $x_0$ we obtain
	\begin{equation*}
		\begin{split}
			F^{ij}D_{j}D_{i}\varphi\leqslant& D_{1}D_{1}F-F-\frac{2}{F}|D_1F|^2+\varphi F^{ii}+C|D\varphi|\\
			\leqslant& D_{1}D_{1}\(\widetilde\zeta u^{\widetilde p}\,\widetilde\Phi(\rho)\)-\widetilde\zeta u^{\widetilde p}\,\widetilde\Phi(\rho)-\frac{2}{\widetilde\zeta u^{\widetilde p}\,\widetilde\Phi(\rho)}|D_1(\widetilde\zeta u^{\widetilde p}\,\widetilde\Phi(\rho))|^2+C(\varphi+|D\varphi|)\\
			\leqslant&\( D_{1}D_{1}(\widetilde\zeta u^{\widetilde p})-\widetilde\zeta u^{\widetilde p}-2\frac{|D_1(\widetilde\zeta u^{\widetilde p})|^2}{\widetilde\zeta u^{\widetilde p}}\)\,\widetilde \Phi(\rho)+C(\varphi+|D\varphi|)\\
			=&\widetilde\zeta u^{\widetilde p}\widetilde\Phi(\rho)\(\widetilde p\,\frac{D_{1}D_{1}u}{u}\!+\!\widetilde p(\widetilde p\!-\!1)\(\frac{D_1u}{u}\)^2\!+\!2\widetilde p\,\frac{D_1u D_1\widetilde\zeta}{u\widetilde\zeta}\!+\!\frac{D_{1}D_{1}\widetilde\zeta}{\widetilde\zeta}\!-\!1\!-\!2\(\widetilde p\,\frac{D_1u}{u}+\frac{D_1\widetilde\zeta}{\widetilde\zeta}\)^2\)\\
			&+C(\varphi+|D\varphi|)\\
			\leqslant&F\(-(\widetilde p+1)-\widetilde p(\widetilde p+1)\(\frac{D_1u}{u}\)^2-2\widetilde p\,\frac{D_1u D_1\widetilde\zeta}{u\widetilde\zeta}+\frac{D_{1}D_{1}\widetilde\zeta}{\widetilde\zeta}-2\(\frac{D_1\widetilde\zeta}{\widetilde\zeta}\)^2\)+C(\varphi+|D\varphi|).
		\end{split}
	\end{equation*}
Indeed, $
\rho D_i\rho=h_{ij}D_ju.$ 
At the contact point, $D_1\rho=\varphi D_1u/\rho$; differentiating once more and using the Codazzi identity and $D_i h_{11}=D_i\varphi$ gives
$$|D_{11}\rho|\leqslant C(\varphi+|D\varphi|).$$ Thus all derivatives falling on $\widetilde\Phi(\rho)$ in the preceding calculation are absorbed into $C(\varphi+|D\varphi|)$. We also used $D_{11}u=\varphi-u$. The Cauchy--Schwarz inequality implies
	\begin{equation*}
		-\widetilde p(\widetilde p+1)\(\frac{D_1u}{u}\)^2-2\widetilde p\,\frac{D_1u D_1\widetilde\zeta}{u\widetilde\zeta}\leqslant \frac{\widetilde p}{\widetilde p+1}\(\frac{D_1\widetilde\zeta}{\widetilde\zeta}\)^2.
	\end{equation*}
	It then holds that
	\begin{equation}\label{34}
		F^{ij}D_{j}D_{i}\varphi\leqslant F\(-(\widetilde p+1)+\frac{D_{1}D_{1}\widetilde\zeta}{\widetilde\zeta}-\frac{\widetilde p+2}{\widetilde p+1}\(\frac{D_1\widetilde\zeta}{\widetilde\zeta}\)^2\)+C(\varphi+|D\varphi|).
	\end{equation} It follows from 
	$D^2\zeta^{-\frac{1}{k+p-1}}+\zeta^{-\frac{1}{k+p-1}}I\geqslant0$ that
	\begin{align}\label{35}
		-(\widetilde p+1)+\frac{D_{1}D_{1}\widetilde\zeta}{\widetilde\zeta}-\frac{\widetilde p+2}{\widetilde p+1}\Big(\frac{D_1\widetilde\zeta}{\widetilde\zeta}\Big)^2=&-(\widetilde p+1)\widetilde\zeta^{\frac{1}{1+\widetilde p}}\(D_{1}D_{1}\widetilde\zeta^{-\frac{1}{1+\widetilde p}}+\widetilde\zeta^{-\frac{1}{1+\widetilde p}}\)\nonumber\\
		=&-(\widetilde p+1)\widetilde\zeta^{\frac{1}{1+\widetilde p}}\(D_{1}D_{1}\zeta^{-\frac{1}{k+p-1}}+\zeta^{-\frac{1}{k+p-1}}\)\leqslant0.
	\end{align}
	From (\ref{34}) and (\ref{35}), we can obtain
	\begin{equation*}
		F^{ij}D_{j}D_{i}\varphi\leqslant C(\varphi+|D\varphi|).
	\end{equation*}
	Therefore, the set $\{\lam_1=0\}$ is open by the strong maximum principle for viscosity solutions in \cite{BD}. Note that $\{\lam_1=0\}$ is also closed. Thus, if $\{\lam_1=0\}$ is not an empty set, we must have 
	$\{\lam_1=0\}=\mS^n$. However, at a minimum point of $u$, $$D^2u+uI\geqslant uI>0,$$ which yields a contradiction.
\end{proof}

We are now in a position to prove the main theorem of this section.

\noindent\begin{proof of theorem 3.1}
Lemma \ref{lem:fixed-min} gives a positive lower bound for $u$ depending on
$\eps$.  Lemma \ref{l2.2} gives
$\rho\leqslant \max_{\Sn}\rho=\max_{\Sn}u\leqslant C,
$ and hence
$$
|D u|^2=\rho^2-u^2\leqslant\rho^2\leqslant  C.
$$
Thus the $C^1$ estimate follows. The $C^2$ estimate 
is obtained in \cite{CH} by the Guan, Ren, and Wang's test function \cite{GRW15}
$$
Q=\log P_m+\frac{mN}{2}|\nabla u|^2+mM\log u \ \ \mathrm{and} \ \ 
P_m=\sum_{j=1}^n\lambda_j^m,
$$
where $\lambda_j$ are the eigenvalues of $W_u$ and $m,N,M$ are chosen by desired.  This yields
$$
\lambda_{\max}(W_u)\le C_\eps .
$$
Thus the equation is uniformly elliptic for fixed $\eps$.   The Evans--Krylov theorem, applied to the concave operator $\sigma_k^{1/k}$,  and Schauder estimates then yield the asserted higher-order estimates.
\end{proof of theorem 3.1}

\section{The \texorpdfstring{$L^p$}{Lp} Christoffel--Minkowski problem}\label{section-5}

 Here we  prove the existence for the weak measure equation \eqref{1.3}. Moreover, we also provide a structural condition satisfied by the densities of uniformly controlled convex bodies for sufficiently large $p$. 

\subsection{A solution to the \texorpdfstring{$L^p$}{Lp} Christoffel--Minkowski problem}\label{subsection-5.1}

Before proving Theorem \ref{t3.6}, we first establish a lemma ensuring that the approximating solutions do not collapse to a single point.

\begin{lemma}\label{lem:large-branch}
	Let $u$ be a positive strictly convex solution of \eqref{eq:general-equation}.  If $\max_{\Sn}u\geqslant2\eps$, then
	\begin{equation}\label{eq:large-lower}
	\max_{\Sn}u\geqslant
		\left(\frac{{\mathord{{\rm min}}}_{\Sn}\zeta}{\binomnk}\right)^{1/(q-p)}.
	\end{equation}
\end{lemma}

\begin{proof}
Let $R=\max_{\Sn}u$ and choose $x_R$ such that $u(x_R)=R$.  Then $Du(x_R)=0$,
	$D^2u(x_R)\leqslant0$, and $W_u(x_R)\leqslant RI$.  Since
	$\rho\circ\bm\alpha^*(x_R)=R\geqslant2\eps$ by Lemma \ref{l2.2}, $\phi_\eps(\rho\circ\bm\alpha^*(x_R))=R^{k+1-q}$.  Hence
	$$
	{\mathord{{\rm min}}}_{\Sn}\zeta\,R^{k+p-q}
	\leqslant
	\zeta(x_R)R^{k+p-q}
	=
	\sigma_k(W_u(x_R))
	\leqslant
	\binomnk R^k ,
	$$
	which is equivalent to \eqref{eq:large-lower}.
\end{proof}

We now prove Theorem \ref{t3.6}. For reference, we restate it here.
\vskip 2mm \noindent {\bf Theorem \ref{t3.6}.} {\it Let $1<p<q\leqslant k+1$, $1\leqslant k<n$, and let $\varepsilon>0$ be sufficiently small. Choose a smooth, nondecreasing function $\phi_\varepsilon:(0,\infty)\to(0,\infty)$ such that
\begin{equation*}
\phi_\varepsilon(s)=
\begin{cases}
s^{k+1-q},&s\geqslant2\varepsilon,\\
s^{k+1+\varepsilon-p},&0<s\leqslant\varepsilon.
\end{cases}
\end{equation*}
Let $\psi\in C^\infty(\mS^n)$ be positive and satisfy \eqref{psi}. Then there exists $K_\varepsilon\in\cK_o$ whose support function $u_{K_\varepsilon}$ is a positive, smooth, and strictly convex solution to
\begin{equation*}
\sigma_k(D^2u(x)+u(x)g_{\mS^n})
=\psi(x)u^{p-1}(x)\phi_\varepsilon
\big(\rho\circ\bm\alpha^*(x)\big)\ \text{ on } \ x\in\mS^n,
\end{equation*}
Moreover, one has  
\begin{equation}\label{maxu2}
\frac1C\leqslant\max_{\mS^n}u_{K_\varepsilon}\leqslant C,
\end{equation}
where $C$ depends only on $n,k,p,q$, and $\psi$, and is independent of $\varepsilon$. If, in addition, $\psi$ is even, then $K_\varepsilon$ is origin-symmetric.}

\vskip 2mm \noindent\begin{proof} For $0\leqslant t\leqslant1$, define
\begin{equation}\label{eq:psi-t}
\psi_t=
\left(
(1-t)\binomnk^{-1/(k+p-1)}
+t\,\psi^{-1/(k+p-1)}
\right)^{-(k+p-1)}.
\end{equation}
Then $\psi_0=\binomnk$, $\psi_1=\psi$, and $\psi_t$ satisfies \eqref{psi} for every $t$.
For fixed $\eps>0$, put
\begin{equation*}
T_{t,\eps}(u)=
\sigma_k(D^2u+uI)-\psi_t(x)u^{p-1}\phi_\eps(\rho_u) \ \ \mathrm{and}\ \ 
 \rho_u=\sqrt{u^2+|Du|^2}.
\end{equation*}
The family $\{\psi_t:0\leqslant t\leqslant1\}$ is bounded in every $C^m$-norm, is bounded away from zero, and satisfies \eqref{psi}. Hence all the estimates in Section \ref{sec:apriori}, with $\zeta=\psi_t$, are uniform in $t$. Moreover,
\begin{equation*}
{\mathord{{\rm min}}}_{t\in[0,1]}{\mathord{{\rm min}}}_{\Sn}\psi_t
={\mathord{{\rm min}}}\left\{\binomnk,{\mathord{{\rm min}}}_{\Sn}\psi\right\}.
\end{equation*}
For convenience, let
\begin{equation*}
M_*:=\max\left\{\binomnk,\max_{\Sn}\psi\right\}, \ \ 
r_\eps:={\mathord{{\rm min}}}\left\{\eps,
\left(\frac{\binomnk}{M_*}\right)^{1/\eps}\right\},  \ \ \mathrm{and}\ \    R_*=
\left(\!
{\mathord{{\rm min}}}\left\{1,\frac{{\mathord{{\rm min}}}_{\Sn}\psi}{\binomnk}\! \right\}
\right)^{1/(q-p)}. 
\end{equation*}

We recall the degree-theoretic facts used below. Let $\mathcal O$
be a bounded open subset of $C^{4,\alpha}(\Sn)$, and let $F$ be a
sufficiently smooth second-order operator, defined on a neighborhood
of $\overline{\mathcal O}$, with values in $C^{2,\alpha}(\Sn)$. Hereafter, the topology for $C^{4,\alpha}(\mathbb S^n)$ is  with respect to the usual $C^{4,\alpha}$ norm $\|\cdot\|_{C^{4,\alpha}}$.   
Assume that $F$ is uniformly elliptic on $\mathcal O$ in Li's
negative-principal-part convention \cite{L89} and that
$0\notin F(\partial\mathcal O)$.
Li (see \cite[Definition 2.2]{L89}) associates with $(F,\mathcal O,0)$ its degree
$\deg_{\mathrm{Li}}(F,\mathcal O,0).$ We use the following properties from \cite[Propositions 2.2--2.4]{L89}. The degree is invariant under uniformly
elliptic homotopies, and a nonzero degree implies the existence
of a zero in $\mathcal O$. Let $u_*\in\mathcal O$ be an isolated nondegenerate zero of $F$,
where nondegeneracy means that the linearization
$G_*=DF(u_*)$ is invertible. Then, for sufficiently small $r>0$
with $\overline{B_r(u_*)}\subset\mathcal O$,
$$\deg_{\mathrm{Li}}(F,B_r(u_*),0)
=
\deg_{\mathrm{Li}}(G_*,B_r(0),0)
=\prod_{\{\mu_i<0\}}(-1)^{m_{\mu_i}},$$
where the product is taken over all negative eigenvalues $\mu_i$ of $G_*$, 
$m_{\mu_i}$ denotes the algebraic multiplicity of $\mu_i$, and $B_r(u_*)$ denotes the neighborhood of $u_*$ with radius $r>0$. If the zeros of $F$ in $\mathcal O$ are precisely
$u_1,\ldots,u_N$ and all are nondegenerate, by \cite[Definition 2.2, Proposition 2.1]{L89} and the additivity of the Leray–Schauder degree,
$$\deg_{\mathrm{Li}}(F,\mathcal O,0)
=
\sum_{j=1}^{N}
\deg_{\mathrm{Li}}(F,B_{r_j}(u_j),0),$$
where  $B_{r_j}$ are sufficiently small, such that, they are pairwise disjoint and
their closures are contained in $\mathcal O$.
For the positive-principal-part operators $T$ used below, we adopt
the convention
$$\deg(T,\mathcal O,0)
:=
\deg_{\mathrm{Li}}(-T,\mathcal O,0).$$
Consequently, an invertible linearization $DT(v_*)$ contributes
$(-1)^{m_+}$, where $v_*\in\mathcal O$ is an isolated nondegenerate zero of $T$, and $m_+$ is the total algebraic multiplicity of its positive
eigenvalues. The {\it a priori} estimates exclude boundary zeros,
allowing a nonzero degree at $t=0$ to be transferred along the
homotopy to obtain a solution at $t=1$. 

  Fix $0<\eps<\eps_0$ where $4\eps_0<{\rm min} \{R_*, 1 \}. $ Theorem \ref{prop:higher} gives a constant
$A_\eps$ such that every solution along the homotopy satisfies
\begin{equation*}
\|u\|_{C^{4,\alpha}(\Sn)}\leqslant A_\eps/2.
\end{equation*}
We also need the following argument: there exists $\delta_\eps>0$ such that every zero of $T_{t,\eps}$ along the homotopy satisfies
\begin{equation}\label{eq:uniform-convexity-homotopy}
W_u\geqslant\delta_\eps I.
\end{equation}
Indeed, otherwise there would be zeros $T_{t_j,\eps}(u_j)=0$ with
${\mathord{{\rm min}}}_{x\in\Sn}\lambda_{{\mathord{{\rm min}}}}(W_{u_j}(x))\to0$. After passing to a subsequence $t_j\to t_\infty$, the higher-order estimates and compact embedding give convergence of $u_j$ to a solution $u_\infty$ of $T_{t_\infty,\eps}(u_\infty)=0$.  Lemma \ref{lem:fixed-min} gives $u_\infty>0$, and we know $W_{u_\infty}\geqslant0$. The constant rank theorem (i.e., Theorem \ref{t3.7}) then gives $W_{u_\infty}>0$ on $\Sn$, contradicting the assumed degeneration. Decreasing $\delta_\eps$ and increasing $A_\eps$ if necessary, we additionally require that $u\equiv1$ satisfies all the strict inequalities below. Define
\begin{align}\label{eq:degree-domain}
\calO_\eps=\Big\{u\in C^{4,\a}(\mS^n):\;&
u>\tfrac12r_\eps,\ \  W_u>\tfrac12\delta_\eps I,\ \
\max_{\Sn}u>\tfrac12R_*, \ \ \mathrm{and} \ \ \|u\|_{C^{4,\alpha}(\Sn)}<A_\eps\Big\},
\end{align} 
which is an open set.
Lemma \ref{lem:fixed-min} gives $\operatorname*{min}_{\Sn}u\geqslant r_\eps$ for every zero of $T_{t,\eps}$. If a zero satisfied $\operatorname*{max}_{\Sn}u=R_*/2$, then $R_*/2>2\eps$ and Lemma \ref{lem:large-branch} would give $\operatorname*{max}_{\Sn}u\geqslant R_*$, a contradiction. Estimate \eqref{eq:uniform-convexity-homotopy} excludes the convexity boundary, and Theorem \ref{prop:higher} excludes the $C^{4,\alpha}$ boundary. Consequently, $T_{t,\eps}(u)\ne0$ for $u\in\partial\calO_\eps$ and $0\leqslant t\leqslant1.$
Therefore the degree of $T_{t,\eps}$ is well defined for $0\leqslant t\leqslant1$ (see e.g. \cite[Section 2]{L89}). Using the homotopic invariance of the degree, we have
$$
\deg(T_{0,\eps},\calO_\eps,0)
=
\deg(T_{1,\eps},\calO_\eps,0).
$$

At $t=0$, after dividing the equation by $\binomnk$, we obtain
\begin{equation}\label{eq:isotropic-model}
\binomnk^{-1}\sigma_k(W_u)
=u^{p-1}\phi_\eps(\rho_u).
\end{equation}
Then every zero of $T_{0,\eps}$ in
$\calO_\eps$ is of the form $u\equiv c$ for some $c>0$ since $\phi_\eps$ is monotone increasing (see e.g. \cite[Corollary 1.3]{LW24}). Since $c>R_*/2>2\eps$, equation \eqref{eq:isotropic-model} becomes
$c^k=c^{k+p-q}$. Because $q>p$, it follows that $c=1$. Thus $u\equiv1$ is the unique zero of $T_{0,\eps}$ in $\calO_\eps$.

We next compute the linearization. Set $u_s=1+sv$. Since
\begin{equation*}
\left.\frac{d}{ds}\right|_{s=0}W_{u_s}=D^2v+vI \ \ \mathrm{and} \ \ 
\sigma_k^{ij}(I)=\binom{n-1}{k-1}\delta_{ij},
\end{equation*}
we have
\begin{equation}\label{eq:linearize-sigma}
\left.\frac{d}{ds}\right|_{s=0}\sigma_k(W_{u_s})
=\binom{n-1}{k-1}(\Delta v+nv).
\end{equation}
Moreover,
\begin{equation*}
\rho_{u_s}=\sqrt{(1+sv)^2+s^2|Dv|^2}\ \ \mathrm{and} \ \  
\left.\frac{d}{ds}\right|_{s=0}\rho_{u_s}=v.
\end{equation*}
Since $2\eps<1$, the definition of $\phi_\eps$ gives
$\phi_\eps(1)=1$ and $\phi_\eps'(1)=k+1-q$. Therefore
\begin{align}
\left.\frac{d}{ds}\right|_{s=0}
\left[u_s^{p-1}\phi_\eps(\rho_{u_s})\right]
 =(p-1)v+(k+1-q)v =(k+p-q)v.\label{eq:linearize-rhs}
\end{align}
Combining \eqref{eq:linearize-sigma} and \eqref{eq:linearize-rhs}, and recalling that $\psi_0=\binomnk$, we find that the linearization $L_0$ of $T_{0,\eps}$ at $u\equiv1$ is
\begin{equation*}
\begin{aligned}
L_0v&=\left.\frac{d}{ds}\right|_{s=0}T_{0,\eps}(u_s)\\
&=\binom{n-1}{k-1}(\Delta v+nv)
-\binomnk(k+p-q)v\\
&=\binom{n-1}{k-1}
\left(\Delta v+\frac{n(q-p)}{k}v\right).
\end{aligned}
\end{equation*}
The eigenspaces of $-\Delta$ on $\Sn$ are the spherical harmonics of degree $\ell$, with eigenvalues
\begin{equation*}
\Lambda_\ell=\ell(\ell+n-1) \ \ \mathrm{for} \ \ \ell=0,1,2,\ldots;
\end{equation*}
see, for example, \cite[Chapter 2]{M66}. Since $1<p<q\leqslant k+1$, we have
\begin{equation*}
0<\frac{n(q-p)}k<n=\Lambda_1.
\end{equation*}
It follows that $L_0$ is invertible. It is positive on the one-dimensional space of constant functions and negative on every spherical harmonic of positive degree. Equivalently, $L_0$ has exactly one positive eigenvalue of multiplicity $1$. It follows that
\begin{equation*}
\deg(T_{1,\eps},\calO_\eps,0)
=\deg(T_{0,\eps},\calO_\eps,0)=-1\ne0.
\end{equation*}
Hence there exists a strictly convex solution $u_\eps\in\calO_\eps$ such that $T_{1,\eps}(u_\eps)=0$.
This is precisely
$$\sigma_k(D^2u_\eps+u_\eps I)=\psi(x)u_\eps^{p-1}\phi_\eps(\rho_\eps).$$
The estimate \eqref{maxu2} and the asserted regularity follow from the construction and Theorem \ref{prop:higher}.

If $\psi$ is even, the same degree argument is carried out on the closed subspaces of even functions in
$C^{4,\alpha}(\mathbb{S}^n)$ and $C^{2,\alpha}(\mathbb{S}^n)$. The operator $T_{t,\varepsilon}$ preserves evenness,
all boundary exclusions remain valid, and the restriction of $L_0$ still has exactly one positive eigenvalue,
corresponding to the constant functions. Therefore the degree in the even subspace is also $-1$, and the
resulting $u_\varepsilon$ is even. Its associated convex body $K_\varepsilon$ is consequently origin-symmetric.
\end{proof}

We now prove Theorem \ref{t1.1} using Theorem \ref{t3.6}. Recall that $\cK$ is the class of convex bodies containing the origin, while $\cK_o$ is the subclass of those containing the origin in their interiors. For quick reference, we restate Theorem \ref{t1.1}.

\vskip 2mm \noindent {\bf Theorem \ref{t1.1}.} \it Let $0<\psi\in C^\infty(\mS^n)$ and $1\leqslant k<n$. If $1<p<k+1$ and $D^2\psi^{-\frac{1}{k+p-1}}+\psi^{-\frac{1}{k+p-1}}g_{\mS^n}$ is positive semi-definite, there is a unique convex body $K\in\cK$ satisfying (\ref{1.3}) with $d\mu=\psi dx$. Moreover, $K$ is an origin-symmetric convex body with a smooth boundary if $\psi$ is even.

  \noindent  \begin{proof}
Let $q=k+1$ be fixed, and let $\eps>0$ be an arbitrarily small number. By Theorem \ref{t3.6}, there exists a convex body $K_{\eps}\in \cK_o$, whose support function $u_{\eps}$  satisfies
\begin{equation*}\int_\om \,dS_k(K_{\eps},x)=
\int_\om\sigma_{k}(K_{\eps},x)dx=\int_\om \psi(x)u_{\eps}^{p-1}\phi_\eps(\rho_{\eps})dx \ \  \text{for any Borel set } \om\subset \mS^n.
\end{equation*}
According to Lemma \ref{lem:upper},  $u_{\eps}\leqslant C$, where $C$ is a constant independent of $\eps$. It follows from Blaschke's selection theorem that we can obtain a sequence $\eps_i\rightarrow 0$ such that,  
$K_{\eps_i}$ converges to a compact convex set $L$ such that $o\in L$. Thus, $u_{\eps_i}$ uniformly converges to $u_L$. This implies that, for $\eta>0$, there exists $i_0(\eta)>0$, 
such that, for all $i\geqslant i_0(\eta)$, \begin{align}
    u_L\leqslant u_{\eps_i}+\eta \ \ \mathrm{on} \ \ \mS^n. \label{unif-L-estimate}
\end{align}   Moreover, since $p>1$, then $u_{\eps_i}^{p-1}$ uniformly converges to $u_L^{p-1}$  due to   $u_{\eps_i}\leqslant C$ for all $i\in \{1, 2, \cdots \}$ and $u_L\leqslant C$. Due to $q=k+1$,  \eqref{tphi} implies that  $\phi_{\eps_i}(\rho_{\eps_i})\leqslant 1$. By \eqref{unif-L-estimate}, for any $i>i_0(\eta)$, one has 
\begin{align*}
&\Big|\int_\om \psi(x)u_{\eps_i}^{p-1}\phi_{\eps_i}(\rho_{\eps_i})dx-\int_\om \psi(x)u_{L}^{p-1}dx\Big|\notag\\
&=\Big|\int_{\om\cap\{\rho_{\eps_i}< 2{\eps_i}\}} \( \psi u_{\eps_i}^{p-1}\phi_{\eps_i}(\rho_{\eps_i})-\psi u_{L}^{p-1} \) dx+\int_{\om\cap\{\rho_{\eps_i}\geqslant 2{\eps_i}\}}\psi  \( u_{\eps_i}^{p-1}-u_{L}^{p-1} \) dx \Big| \notag\\
&\leqslant\int_{\om\cap\{\rho_{\eps_i}\leqslant 2{\eps_i}\}} \psi u_{\eps_i}^{p-1} \phi_{\eps_i} (\rho_{\eps_i})dx+\int_{\om\cap\{u_{\eps_i}\leqslant 2{\eps_i}\}} \psi u_{L}^{p-1} dx+\Big|\int_{\om\cap\{\rho_{\eps_i}\geqslant 2{\eps_i}\}} \psi\(  u_{\eps_i}^{p-1}-u_{L}^{p-1} \) dx\Big|\notag\\
&\leqslant C\((2{\eps_i})^{p-1}+\big(2{\eps_i}+\eta\big)^{p-1}\)+\int_{\om\cap\{\rho_{\eps_i}\geqslant 2{\eps_i}\}}\psi \Big|u_{\eps_i}^{p-1}-u_{L}^{p-1}\Big| dx.\notag 
\end{align*} Taking the limit as $\eps_i\rightarrow 0$ and then as $\eta\rightarrow0$, one gets, for any Borel set $\omega\subset\mS^n,$
\begin{equation}\label{dsk}
\lim_{i\rightarrow \infty}\int_{\omega} \,d S_k(K_{\eps_i},x)=\lim_{i\rightarrow \infty} \int_\om \psi(x)u_{\eps_i}^{p-1}\phi_{\eps_i}(\rho_{\eps_i})dx=\int_\om \psi(x)u_{L}^{p-1}dx.
\end{equation} Together with  \eqref{dsk} and Theorem \ref{t2.4}, the convex set $L$ satisfies
\begin{equation}\label{3.36}
\int_\om dS_k(L,x)=\int_\om \psi(x)u_{L}^{p-1}dx  \quad   \text{for any  Borel set } \om\subset \mS^n.
\end{equation}

Finally, we shall show that $L$ is a convex body. By \eqref{maxu2},
\begin{equation*}
\max u_{L}\geqslant 1/C>0. 
\end{equation*} As $o\in L$, the compact convex set $L$ is not the singleton set $\{o\}$. Let $u_L(x_0)=\max u_L$.  Next choose a neighborhood $A\subset\mS^n$ of $x_0$, such that,
\begin{equation*}
	u_L(x)\geqslant \frac1{2C} \ \  \mathrm{for \ any} \ x\in A.
\end{equation*}

We may assume that the compact convex set $L$ is contained in a subspace $$w^\bot=\{x\in\mR^{n+1}:\la x, w\ra=0\},$$ for some direction $w \in\mS^n$. Note that $L$ satisfies (\ref{3.36}) and clearly $x_0\in w^\bot$. Recall that the second-order derivatives of the support function of any convex set $L$ exist almost everywhere on $\mS^n$ with respect to the spherical measure. Consequently, $\sigma_k(L,x)$ is well defined almost everywhere on $\mS^n$. Moreover, by the argument in the proof of \cite[Proposition 5.5]{PS}, it follows that $\sigma_k^{w^{\perp}}(L,x)$ is well defined almost everywhere on $\mS^n\cap {w^{\perp}}$. On the other hand, it was shown in \cites{HD1,HD2} that $\sigma_k(L,x)$ coincides with the density of the absolutely continuous part of the measure $dS_k(L,x)$. Furthermore, by \eqref{3.36}, the measure $dS_k(L,x)$ is absolutely continuous with respect to the standard measure on the sphere. Hence, $\sigma_k(L,x)$ is precisely the density function of $dS_k(L,x)$. Let 
$B\subset \mS^n$ denote the set of points at which the second-order derivatives of the support function $u_L$ do not exist. Thus, the spherical measure of $B$ is zero. Note that $w^\perp\cap (A\setminus B)$ has positive $(n-1)$-dimensional Hausdorff measure by Proposition \ref{p2.5} since $u_K$ is twice differentiable at $x$ if and only if it is twice differentiable at $\widetilde{x}$ by the proof of \cite[Proposition 5.5]{PS}. Then $\sigma_{k}^{w^{\perp}}(L,\cdot)$ cannot be zero almost everywhere on $w^\perp\cap (A\setminus B)$; as otherwise, it follows from Proposition \ref{p2.5} that $\sigma_{k}(L,\cdot)$ (and hence, $\psi$) is zero almost everywhere on $A\setminus B$. Thus, there is a constant $c'>0$, such that, the set
$$\Omega:=\big\{x\in w^{\perp}\cap(A\setminus B):u_L^{1-p}(x)\sigma_{k}^{w^{\perp}}(
L,x)>c'\big\}$$ has positive $(n-1)$-dimensional Hausdorff measure. Consequently, for $t\in(0,1]$, the set
$$\Omega_t:=\big\{x\in\mS^n:\tilde{x}\in\Omega \ \ \mathrm{such\ that}\ \langle x,\tilde{x}\rangle<t\big\}$$ also has positive $n$-dimensional Hausdorff measure. It is clear that  $u_L(x)=\langle x,\tilde{x}\rangle u_L(\tilde{x})$ for any $x\in \mS^n$. Thus,  Proposition \ref{p2.5} yields, for $p>1$ and for every $x\in\Omega_t\setminus B$, 
\begin{align*}
	\psi(x)=\langle x,\tilde{x}\rangle^{1-p}u_L(\tilde{x})^{1-p}\sigma_{k}(L,x)=
    \langle x,\tilde{x}\rangle^{1-p-k}u_L^{1-p}(\tilde{x})\sigma_{k}^{w^{\perp}}(L,\tilde{x})	>c't^{1-p-k}. 
\end{align*} This becomes impossible for sufficiently small $t$, as the lower bound tends to $\infty$ if $t\rightarrow 0^+.$ This concludes that $L$ is a convex body. The uniqueness of solutions has been proved in \cites{GX,LE}. 

In the even case we choose the origin-symmetric approximating bodies supplied by Theorem \ref{t3.6}. Since $L$ is full-dimensional and origin-symmetric, the origin lies in its interior and
$c_2:={\mathord{{\rm min}}}_{\Sn}u_L>0$. By uniform convergence, $u_{\eps_i}\geqslant c_2/2$ for all sufficiently large $i$. After increasing $i$ once more, $c_2/2>2\eps_i$, so
$\phi_{\eps_i}(\rho_{\eps_i})\equiv1$ and $u_{\eps_i}$ solves the original equation \eqref{1.1}. The $C^2$ estimate in \cite[Theorem 3.5]{CH}, followed by the Evans--Krylov and Schauder estimates, gives uniform higher-order bounds along this subsequence. Passing to a further subsequence yields smooth convergence to $u_L$. Finally, Theorem \ref{t3.7}, with $\Phi\equiv1$, shows that $D^2u_L+u_LI>0$. Hence $L$ has a smooth, strictly convex boundary.
\end{proof}

\begin{remark}\label{rem:boundary-origin}
The origin need not lie in the interior of the body in Theorem \ref{t1.1}, even under the strict form of \eqref{psi}. Indeed, the examples in \cite[Proposition 5.1]{GX} can be written as follows. For $\alpha>1$ sufficiently close to $1$, set $z=x_{n+1}$,  
$$
u_\alpha(x)=(1-z)^\alpha,\ \ \mathrm{and} \ \ 
p-1=\frac{k(\alpha-1)}{\alpha}.
$$ It holds that 
$$
\begin{aligned}
\psi_\alpha(x)
={}&\frac{(n-1)!}{k!(n-k)!}
(1+(\alpha-1)z)^{k-1}
\bigl[n+k\alpha(\alpha-1)+(n+k\alpha)(\alpha-1)z\bigr]
\end{aligned}
$$
is positive and smooth satisfying 
$\sigma_k(W_{u_\alpha})=\psi_\alpha u_\alpha^{p-1}$.
Moreover, $W_{u_\alpha}\geqslant0$ and
$$D^2\psi_\alpha^{-1/(k+p-1)}
+\psi_\alpha^{-1/(k+p-1)}I>0$$
when $\alpha$ is sufficiently close to $1$. The support function $u_\alpha$ vanishes only at $e_{n+1}$, while the corresponding convex body has positive width in every direction. Consequently, this body is full-dimensional, with the origin lying on its boundary.
\end{remark}

\subsection{A structural condition for large $p$}\label{subsection-5.2}

\normalfont Here, we prove a structural condition for the densities generated by uniformly controlled convex bodies when $p$ is sufficiently large. For readers' convenience, here we state Theorem \ref{t1.4} again.
Let  $\mathcal{K}^{4}_{o,+}$ be the family of convex bodies such that  each  $K\in \mathcal{K}^{4}_{o,+}$ is  a   convex  body   that  has $C^4$  boundary, strictly positive curvature,  and  contains  the  origin  in  its  interior. Recall that $\cB_{\Lambda}\subset \mathcal{K}^{4}_{o,+}$
denotes a nonempty family of convex bodies such that
there exists a constant $C_\Lambda>0$,
depending only on $n,k,\Lambda$, for which
every $K\in\cB_\Lambda$ satisfies
\begin{equation*}
\lVert u_K\rVert_{C^4}\leqslant C_\Lambda,\ \ 
u_K\geqslant\frac1{C_\Lambda},\ \ \mathrm{and}\ \ 
D^2u_K+u_Kg_{\mS^n}
\geqslant\frac1{C_\Lambda}g_{\mS^n}.
\end{equation*}

\begin{theorem}\label{t1.4-1}

For any $\cB_\Lambda$, there exists $p_\Lambda>1$, depending only on $n,k$, and $C_\Lambda$, such that, for every $p\geqslant p_\Lambda$ and $K\in\cB_\Lambda$, the density of the $k$-th $L^p$ surface area measure
$f_{K,p}=u_K^{1-p}\sigma_k(D^2u_K+u_Kg_{\mS^n})$
 satisfies
\begin{equation*}
D^2f_{K,p}^{-\frac1{p+k-1}}
+f_{K,p}^{-\frac1{p+k-1}}g_{\mS^n}>0.
\end{equation*}

 More quantitatively, for a fixed $K\in\mathcal K^4_{o,+}$, set
\begin{align*}
H_K&:=k\log u_K+\log\sigma_k(W_{u_K}),\\
c_K&:=\min_{\substack{x\in\Sn\\ \xi\in T_x\Sn,\ |\xi|=1}}
 W_{u_K}(x)[\xi,\xi]>0,\\
A_K&:=2\|Du_K\|_\infty\|DH_K\|_\infty
+\|u_K\|_\infty\|D^2H_K\|_\infty.
\end{align*}
Then the asserted positivity holds whenever $p>1$ and
\begin{equation}\label{eq:quantitative-p-threshold}
p+k-1\geqslant\frac{2A_K}{c_K}.
\end{equation}
Here tensor norms are taken with respect to the round metric.
 
\end{theorem}

\begin{proof}
Fix $K\in\mathcal K^4_{o,+}$.
For $p>1$, one has $p+k-1>0$, and
$$
v:=f_{K,p}^{-1/(p+k-1)}
=u_K\exp(-H_K/(p+k-1)).
$$
Direct differentiation gives
\begin{equation}\label{eq:quantitative-transformed-tensor}
D^2v\!+\!vg_{\Sn}
\!=e^{-\frac{H_K}{p+k-1}}\bigg(\!
W_{u_K}
 \!-\!\frac{Du_K\!\otimes\! DH_K\!+\! DH_K\!\otimes \! Du_K\!+\!u_KD^2H_K}{p+k-1}\!
+\!\frac{u_K DH_K\!\otimes\! DH_K}{(p+k-1)^2}\!
\bigg).
\end{equation}
The final term inside the brackets is positive semidefinite.
Hence, for every unit tangent vector $\xi$,
\begin{align*}
 e^{\frac{H_K}{p+k-1}}(D^2v+vg_{\Sn})[\xi,\xi] 
  \geqslant W_{u_K}[\xi,\xi]
-\frac{\left(
2|Du_K|\,|DH_K|+u_K|D^2H_K|
\right)}{p+k-1} 
 \geqslant c_K-\frac{A_K}{p+k-1}.
\end{align*}
If \eqref{eq:quantitative-p-threshold} holds, then
$$
\frac{A_K}{p+k-1}\leqslant\frac{c_K}{2},
$$
and consequently
$$
(D^2v+vg_{\Sn})[\xi,\xi]
\geqslant\frac12c_K e^{-H_K/(p+k-1)}>0.
$$

To obtain a uniform threshold on $\cB_\Lambda$, its
defining bounds give, uniformly in $K\in\cB_\Lambda$,
$$
c_K\geqslant C_\Lambda^{-1} \ \ \mathrm{and}\ \ 
\|H_K\|_{C^2(\Sn)}\leqslant M_\Lambda,
$$
where $M_\Lambda\geqslant1$ depends only on
$n,k,C_\Lambda$. Indeed, the $C^4$ bound controls
$W_{u_K}$ through order two, while the positive
lower bounds for $u_K$ and $W_{u_K}$ control the
derivatives of their logarithms. In particular, one has 
$$
A_K\leqslant3C_\Lambda M_\Lambda \ \ \mathrm{and} \ \ 
\frac{2A_K}{c_K}\leqslant
6C_\Lambda^2M_\Lambda.
$$
Thus one may choose
$p_\Lambda:=
\max\{2,\,1-k+6C_\Lambda^2M_\Lambda\}.$ 
The proof has been completed.
\end{proof}

\appendix
\renewcommand{\theequation}{\Alph{section}.\arabic{equation}}

\makeatletter
\renewcommand{\@seccntformat}[1]{Appendix:\quad}
\makeatother

\section{Two counterexamples to weaker assumptions}\label{app:semidefinite-extension}

Firstly, we demonstrate that
the uniform positive-definiteness assumption in Theorem \ref{t1.4} cannot, in general, be replaced by
\begin{equation}\label{eq:appendix-weaker-assumptions}
D^2u_K+u_Kg_{\mS^n}\geqslant0\ \ \mathrm{and}\ \ 
\sigma_k(D^2u_K+u_Kg_{\mS^n})\geqslant c>0,
\end{equation}
even if the conclusion of that theorem is weakened from positive definiteness to positive semidefiniteness.

\begin{proposition}\label{prop:semidefinite-counterexample}
Let $n\geqslant2$ and $1\leqslant k<n$. There is a positive function $u\in C^\infty(\mS^n)$ such that
\begin{equation*}
W_u=D^2u+ug_{\mS^n}\geqslant0
\ \ \mathrm{and}\ \ 
\sigma_k(W_u)\geqslant c,
\end{equation*}
but, for every $p>1$, the function $
\psi_p=u^{1-p}\sigma_k(W_u)$ 
does not satisfy
\begin{equation*}
D^2\psi_p^{-1/(p+k-1)}
+\psi_p^{-1/(p+k-1)}g_{\mS^n}\geqslant0.
\end{equation*}
\end{proposition}

\begin{proof}
Let $\{e_i\}_{i=1}^{n+1}$ be the standard orthonormal basis of $\mathbb{R}^{n+1}$. For $x\in\mS^n$, set
$$
z=x_{n+1}:=\la x,e_{n+1}\ra,
$$
and consider the rotationally symmetric function
\begin{equation}\label{eq:appendix-support-function}
u(x)=U(z):=1-\frac12z^2+\frac1{12}z^4.
\end{equation}
Clearly, $U>0$ on $[-1,1]$.

Let $\a_1$ denote the unit vector in the meridional direction, and let $\a_2,\ldots,\a_n$ be orthonormal vectors tangent to the latitude sphere through $x$. Denoting by $\bar\nabla$ the Euclidean connection on $\mathbb{R}^{n+1}$, we have
\begin{align*}
Dz=\bar\nabla z-\la\bar\nabla z,x\ra x=\bar\nabla\la x,e_{n+1}\ra
-\la\bar\nabla\la x,e_{n+1}\ra,x\ra x=e_{n+1}-\la e_{n+1},x\ra x.
\end{align*}
Thus,
$
Dz=\sqrt{1-z^2}\,\a_1,
$
since $z$ is independent of $\a_2,\ldots,\a_n$. Moreover, for $i,j\in\{1,\ldots,n\}$,
\begin{align}
D^2z(\a_i,\a_j)
 =\la D_{\a_i}(Dz),\a_j\ra =\la \bar\nabla_{\a_i}(Dz),\a_j\ra =-z\la\a_i,\a_j\ra =-z\delta_{ij}.
\label{D2z}
\end{align}
It follows that
$$
\begin{aligned}
W_u &
:=D^2u+ug_{\mS^n}
=U''(z)\,Dz\otimes Dz+U'(z)D^2z+U(z)g_{\mS^n}\\
&=\bigl((1-z^2)U''(z)-zU'(z)+U(z)\bigr)
\a_1\otimes\a_1 +\bigl(U(z)-zU'(z)\bigr)
\sum_{i=2}^n\a_i\otimes\a_i.
\end{aligned}
$$
Thus, the eigenvalues of $W_u$ are
\begin{align*}
\lambda_1(z)
&=(1-z^2)U''(z)-zU'(z)+U(z)
=z^2\left(\frac52-\frac54z^2\right),\\
\lambda_2(z)&=\cdots=\lambda_n(z)
=U(z)-zU'(z)
=1+\frac12z^2-\frac14z^4.
\end{align*}
Both eigenvalues are nonnegative on $[-1,1]$, and $\lambda_2$ is strictly positive there. Hence $W_u\geqslant0$. In particular, the one-homogeneous extension of $u$ is convex, so $u$ is the support function of a convex body containing the origin in its interior. Moreover, since $\lambda_2\geqslant1$ and $k<n$,
\begin{equation}\label{eq:appendix-sigma-k}
\sigma_k(W_u)
\geqslant\binom{n-1}{k}\lambda_2^k
\geqslant\binom{n-1}{k}.
\end{equation}
Thus $u$ satisfies the two conditions in \eqref{eq:appendix-weaker-assumptions}, with $c=\binom{n-1}{k}$. Nevertheless, $W_u$ has a zero eigenvalue in the meridional direction along the equator $\{z=0\}$.

Fix $p>1$. Let 
$$
m=p+k-1 \ \ \mathrm{and} \ \ \phi_p:=\psi_p^{-1/m}
=u^{(p-1)/m}\sigma_k(W_u)^{-1/m}.
$$
At any point on the equator $\{z=0\}$, the preceding formulas give
$$
\lambda_1=0 \ \ \mathrm{and} \ \ 
\lambda_2=\cdots=\lambda_n=1,
$$
as well as
$
D\lambda_1(\a_1)=D\lambda_2(\a_1)=0.
$ Moreover,
$$
D^2\lambda_1(\a_1,\a_1)=5 \ \ \mathrm{and}\ \ 
D^2\lambda_2(\a_1,\a_1)=\cdots
=D^2\lambda_n(\a_1,\a_1)=1.
$$
Note that 
$$
\sigma_k(W_u)
=\binom{n-1}{k}\lambda_2^k
+\binom{n-1}{k-1}\lambda_1\lambda_2^{k-1}.
$$ Thus, one can get at the equator,
$$
\sigma_k(W_u)=\binom{n-1}{k}, \ \ 
D\sigma_k(W_u)(\a_1)=0, \ \ \mathrm{and} \ \ 
D^2\sigma_k(W_u)(\a_1,\a_1)
=k\binom{n-1}{k}
+5\binom{n-1}{k-1}.
$$
Moreover, $
u=1, Du(\a_1)=0,$ and $ 
D^2u(\a_1,\a_1)=-1.
$ 
Using
$
 \binom{n-1}{k-1}  
=\frac{k}{n-k} \times \binom{n-1}{k},
$
we find that
$$
\left(
D^2\phi_p+\phi_p g_{\mS^n}
\right)[\a_1,\a_1]
=
-\frac{5k}{(p+k-1)(n-k)}
\binom{n-1}{k}^{-1/(p+k-1)}
<0
$$
at every equatorial point. Therefore,
$$
D^2\psi_p^{-1/(p+k-1)}
+\psi_p^{-1/(p+k-1)}g_{\mS^n}
$$
is not positive semidefinite for any $p>1$.
\end{proof}

Proposition \ref{prop:semidefinite-counterexample} shows that semidefiniteness of $D^2u+ug_{\mS^n}$, together with a positive lower bound for $\sigma_k$, does not imply the structural condition used in Theorem \ref{t1.1}. One may ask whether the conclusion becomes valid uniformly for a family if every member is strictly convex, although no uniform lower bound for its principal radii is assumed. The next proposition gives a negative answer for every $1\leqslant k<n$.

\begin{proposition}\label{prop:no-uniform-p}
Let $n\geqslant2$ and $1\leqslant k<n$. There exist a constant $C\geqslant1$ and a family $
\{K_\delta:0<\delta\leqslant\delta_0\}\subset \mathcal K^4_{o,+}$ 
such that, uniformly in $\delta$,
\begin{align} \label{eq:appendix-uniform-family}
\|u_{K_\delta}\|_{C^4}\leqslant C,
\  \
u_{K_\delta}\geqslant\frac1C,
 \ \ \mathrm{and} \ \ 
\sigma_k(D^2u_{K_\delta}+u_{K_\delta}g_{\mS^n}) & \geqslant\frac1C,
\\ \label{eq:appendix-pointwise-strict}
 D^2u_{K_\delta}+u_{K_\delta}g_{\mS^n} &>0.
\end{align}
Nevertheless, there is no number $p_0>1$ such that, for every $p\geqslant p_0$ and every $0<\delta\leqslant\delta_0$, the density
$
f_{\delta,p}
=u_{K_\delta}^{1-p}
\sigma_k(D^2u_{K_\delta}+u_{K_\delta}g_{\mS^n})$ 
satisfies
\begin{equation}\label{eq:appendix-failed-structural}
D^2f_{\delta,p}^{-1/(p+k-1)}
+f_{\delta,p}^{-1/(p+k-1)}g_{\mS^n}\geqslant0.
\end{equation}
\end{proposition}

\begin{proof}
Let $\{e_i\}_{i=1}^{n+1}$ be the standard orthonormal basis of $\mathbb{R}^{n+1}$. For $x\in\mS^n$, set
$
z=x_{n+1}:=\la x,e_{n+1}\ra,
$
and define
\begin{equation}\label{eq:appendix-parallel-support}
u_\delta(x)=U_\delta(z)
:=1-\frac12z^2+\frac1{12}z^4+\delta,
\qquad \delta>0.
\end{equation}
Clearly, $U_\delta\geqslant1/2$ on $[-1,1]$.

Let $\a_1$ be the unit vector in the meridional direction, and let $\a_2,\ldots,\a_n$ be orthonormal vectors tangent to the latitude sphere through $x$. By the calculation in the above proposition,
$$
Dz=\sqrt{1-z^2}\,\a_1
 \ \ \mathrm{and} \ \ 
D^2z(\a_i,\a_j)=-z\delta_{ij}.
$$
Therefore, we have
$$
\begin{aligned}
W_\delta
:=D^2u_\delta+u_\delta g_{\mS^n}
&=\bigl((1-z^2)U_\delta''(z)-zU_\delta'(z)+U_\delta(z)\bigr)
\a_1\otimes\a_1+\bigl(U_\delta(z)-zU_\delta'(z)\bigr)
\sum_{i=2}^n\a_i\otimes\a_i.
\end{aligned}
$$
Thus, the eigenvalues of $W_\delta$ are
\begin{align}
\lambda_{1,\delta}(z)
&=(1-z^2)U_\delta''(z)-zU_\delta'(z)+U_\delta(z)=z^2\left(\frac52-\frac54z^2\right)+\delta,
\label{eq:appendix-meridional-radius}\\
\lambda_{2,\delta}(z)&=\cdots=\lambda_{n,\delta}(z)
=U_\delta(z)-zU_\delta'(z)=1+\frac12z^2-\frac14z^4+\delta.
\label{eq:appendix-latitude-radius}
\end{align}
Both eigenvalues are strictly positive on $[-1,1]$. Hence $W_\delta>0$ on $\mS^n$, and $u_\delta$ is the support function of a body $K_\delta\in\mathcal K^4_{o,+}$.

Since $u_\delta\geqslant1/2$ and the $C^4$-norm of $u_\delta$ is bounded independently of $0<\delta\leqslant1$, the first two bounds in \eqref{eq:appendix-uniform-family} hold uniformly. Moreover, \eqref{eq:appendix-latitude-radius} gives
$$
\lambda_{2,\delta}=\cdots=\lambda_{n,\delta}\geqslant1.
$$
Since $k<n$, one may select all $k$ factors in $\sigma_k(W_\delta)$ from the $n-1$ latitudinal eigenvalues. Hence
\begin{equation}\label{eq:appendix-sigma-k-lower}
\sigma_k(W_\delta)
\geqslant\binom{n-1}{k}\lambda_{2,\delta}^k
\geqslant\binom{n-1}{k}
\geqslant1.
\end{equation}
This proves all the uniform assertions in \eqref{eq:appendix-uniform-family}, as well as the pointwise strict positivity in \eqref{eq:appendix-pointwise-strict}.

It remains to show that no uniform threshold $p_0$ in \eqref{eq:appendix-failed-structural} can exist. Let
$
m=p+k-1.
$
Then
\begin{equation}\label{eq:appendix-transformed-density}
f_{\delta,p}^{-1/m}
=u_\delta^{(p-1)/m}\sigma_k(W_\delta)^{-1/m}
=u_\delta\exp\left(
-\frac{k\log u_\delta+\log\sigma_k(W_\delta)}{m}
\right).
\end{equation}

Fix a point $x\in\mS^n$ on the equator, namely $z=0$. By \eqref{eq:appendix-meridional-radius}, \eqref{eq:appendix-latitude-radius}, and the preceding computation of $Dz$ and $D^2z$, we have, when $\delta=0$,
$$
\lambda_{1,0}=0,
\  \
\lambda_{2,0}=\cdots=\lambda_{n,0}=1,
 \ \ \mathrm{and} \ \ 
D\lambda_{1,\delta}(\a_1)=\cdots=D\lambda_{n,\delta}(\a_1)=0,
$$
together with
$$
D^2\lambda_{1,\delta}(\a_1,\a_1)=5
 \ \ \mathrm{and} \ \ 
D^2\lambda_{2,\delta}(\a_1,\a_1)=\cdots
=D^2\lambda_{n,\delta}(\a_1,\a_1)=1.
$$
Since there is one meridional eigenvalue and $n-1$ equal latitudinal eigenvalues,
$$
\sigma_k(W_\delta)
=\binom{n-1}{k}\lambda_{2,\delta}^k
+\binom{n-1}{k-1}\lambda_{1,\delta}\lambda_{2,\delta}^{k-1}.
$$
Consequently, at the equator and for $\delta=0$,
$$
\sigma_k(W_0)=\binom{n-1}{k},\  \
D\sigma_k(W_0)(\a_1)=0, \ \ \mathrm{and} \ \ 
D^2\sigma_k(W_0)(\a_1,\a_1)
=k\binom{n-1}{k}
+5\binom{n-1}{k-1}.
$$
Moreover,
$
u_0=1,\   \
Du_0(\a_1)=0,
 \ \ \mathrm{and} \ \ 
D^2u_0(\a_1,\a_1)=-1.
$
Using $ \binom{n-1}{k-1}  
=\frac{k}{n-k} \times \binom{n-1}{k},$
we obtain
\begin{align}
D^2\left(
k\log u_0+\log\sigma_k(W_0)
\right)(\a_1,\a_1)
=-k+\frac{k\binom{n-1}{k}+5\binom{n-1}{k-1}}{\binom{n-1}{k}}=\frac{5k}{n-k}>0.
\label{eq:appendix-H-positive}
\end{align}
By continuity, after decreasing $\delta_0>0$ if necessary, there exists $c_{n,k}>0$ such that
\begin{equation}\label{eq:appendix-H-uniform}
D^2\left(
k\log u_\delta+\log\sigma_k(W_\delta)
\right)(\a_1,\a_1)
\geqslant c_{n,k}
\end{equation}
at every equatorial point, for all $0<\delta\leqslant\delta_0$.

At the equator,
$$
Du_\delta(\a_1)=0,\   \
D\left(
k\log u_\delta+\log\sigma_k(W_\delta)
\right)(\a_1)=0, \ \ \mathrm{and} \ \ 
D^2u_\delta(\a_1,\a_1)+u_\delta=\delta.
$$
Differentiating \eqref{eq:appendix-transformed-density} in the $\a_1$-direction gives
\begin{align}
&\left(
D^2f_{\delta,p}^{-1/m}
+f_{\delta,p}^{-1/m}g_{\mS^n}
\right)[\a_1,\a_1]\notag\\
&\qquad
=\exp\left(
-\frac{k\log u_\delta+\log\sigma_k(W_\delta)}{m}
\right)
\left[
\delta
-\frac{u_\delta}{m}
D^2\left(
k\log u_\delta+\log\sigma_k(W_\delta)
\right)(\a_1,\a_1)
\right].
\label{eq:appendix-negative-direction}
\end{align}

Now let $P>1$ be arbitrary and choose $p=P$, so that $m=P+k-1$. Since $u_\delta\geqslant1$ at the equator, \eqref{eq:appendix-H-uniform} implies that the right-hand side of \eqref{eq:appendix-negative-direction} is negative whenever
$$
0<\delta<
{\mathord{{\rm min}}}\left\{
\delta_0,\frac{c_{n,k}}{P+k-1}
\right\}.
$$
Thus \eqref{eq:appendix-failed-structural} fails for some member of the family at $p=P$. Since $P>1$ was arbitrary, no threshold depending only on the uniform constants in \eqref{eq:appendix-uniform-family} can exist.
\end{proof}

\begin{remark}\label{rem:fixed-body-threshold}
For each fixed $K\in\mathcal K^4_{o,+}$, compactness of $\mS^n$
gives
$$D^2u_K+u_Kg_{\mS^n}\geqslant c_Kg_{\mS^n}$$
for some $c_K>0$. Theorem \ref{t1.4-1}
therefore yields the structural condition for all sufficiently
large $p$, with a sufficient threshold involving $c_K^{-1}$.
To verify the sharpness of this order, we consider the family
$K_\delta$ constructed in Proposition \ref{prop:no-uniform-p}, whose support functions are $$u_\delta(x)=U_\delta(z)
:=1-\frac12z^2+\frac1{12}z^4+\delta.$$ For this family, it follows from \eqref{eq:appendix-meridional-radius} and \eqref{eq:appendix-latitude-radius} that 
$c_{K_\delta}=\delta$, while
$\|u_{K_\delta}\|_{C^4}$, $\|H_{K_\delta}\|_{C^2}$, and hence
$A_{K_\delta}$ remain bounded independently of $\delta$, where
$$
H_K=k\log u_K+\log\sigma_k(W_{u_K}).$$
Thus \eqref{eq:quantitative-p-threshold} provides a sufficient
threshold of order $O(\delta^{-1})$. On the other hand, at the equator, a direct calculation shows
$$D^2H_{K_\delta}(\alpha_1,\alpha_1)
=
\frac{k(5+4\delta)}
{(1+\delta)((n-k)+n\delta)},$$
where $\alpha_1$ is the unit meridional direction used in the proof
of Proposition \ref{prop:no-uniform-p}. Since
$u_{K_\delta}=1+\delta$ at the equator, the expression in
\eqref{eq:appendix-negative-direction} is negative whenever
\begin{equation}\label{eq:appendix-sharp-threshold}
p+k-1<
\frac{k(5+4\delta)}
{\delta((n-k)+n\delta)}
=
\frac{5k}{n-k}\,\delta^{-1}+O(1)
\qquad\text{as }\delta\downarrow0.
\end{equation}
Consequently, any threshold must be bounded below by a positive multiple
of $c_{K_\delta}^{-1}=\delta^{-1}$ for sufficiently small $\delta$. Together with
the sufficient upper bound from
\eqref{eq:quantitative-p-threshold}, this shows that
$c_{K_\delta}^{-1}$ is the optimal order of the threshold.
\end{remark}

\vskip 2mm  {\bf Acknowledgment.} 
The research of  GL was supported by NSFC (12261105). 
The research of DW was supported by Natural Science Basic Research Program of Shaanxi Province of China (2026JC-YBMS-0065) and China Scholarship Council (202406300068). 
The research of DY was supported by an NSERC grant. 

\vskip 2mm  {\bf Conflict Of Interest Statement.} The authors declare that there are no conflicts of interest.

\vskip 2mm  {\bf Data Availability.} 
No datasets were generated or analyzed, hence data sharing is not applicable.

\bigbreak

\noindent Shanwei Ding,  {\tt dingsw@hust.edu.cn} \\
School of Mathematics and Statistics, Huazhong University of Science and
Technology, Wuhan, Hubei, 430074, China\\

\noindent  Guanghan Li, {\tt ghli@whu.edu.cn} \\
School of Mathematics and Statistics, Wuhan University, 
Wuhan, Hubei, 430072, China\\

\noindent  Denghui Wu,  {\tt  wudenghui66@nwafu.edu.cn, wudenghui66@163.com}\\ 
College of Science, Northwest A\&F University,
Yangling, Shaanxi, 712100, China\\

\noindent  Deping Ye, {\tt deping.ye@mun.ca}\\
Department of Mathematics and Statistics, Memorial University of Newfoundland, 
St. John's, Newfoundland, A1C 5S7, Canada  
\end{document}